%% file: main-arxiv.tex
\pdfoutput=1 
\documentclass[journal]{IEEEtran}

\usepackage{amsmath,amssymb,amsfonts}
\usepackage{amsthm}
\usepackage{graphicx}
\usepackage{booktabs}
\usepackage{siunitx}
\usepackage{xcolor}
\usepackage{url}
\usepackage{cite}
\usepackage{algorithm}
\usepackage{algpseudocode}

\newcommand{\PARstart}[2]{\IEEEPARstart{#1}{#2}}

\makeatletter
\def\Figure[#1](#2)[#3]#4#5{%
  \begin{figure}[#1]\centering
    \includegraphics[#3]{#4}%
    \caption{#5}%
  \end{figure}}
\makeatother

\theoremstyle{plain}
\newtheorem{theorem}{Theorem}
\newtheorem{lemma}{Lemma}
\newtheorem{proposition}{Proposition}

\theoremstyle{definition}
\newtheorem{assumption}{Assumption}
\newtheorem{definition}{Definition}
\theoremstyle{remark}
\newtheorem{remark}{Remark}

\newcommand{\R}{\mathbb{R}}

\newcommand{\Prob}[1]{\mathrm{Pr}\!\left[#1\right]}
\newcommand{\N}{\mathcal{N}}
\newcommand{\tube}{\mathcal{T}}
\newcommand{\backoff}{\beta}
\newcommand{\Ak}{A_K}
\newcommand{\Wset}{\mathcal{W}}
\newcommand{\cmark}{\textcolor{green!55!black}{\checkmark}}
\newcommand{\xmark}{\textcolor{red!85!black}{\ensuremath{\times}}}

\newcommand{\tightdisplays}{%
  \setlength{\abovedisplayskip}{3pt plus 1pt minus 1pt}%
  \setlength{\belowdisplayskip}{3pt plus 1pt minus 1pt}%
  \setlength{\abovedisplayshortskip}{2pt plus 1pt minus 1pt}%
  \setlength{\belowdisplayshortskip}{2pt plus 1pt minus 1pt}}

\begin{document}

\title{Dynamics-Shaped Ellipsoidal Tubes for Chance-Constrained MPC:
  Error Prediction and the Region of Attraction}

\author{Bongsob~Song%
  \thanks{B.~Song is with the Department of Mobility Engineering, Ajou University,
    Suwon 16499, South Korea (e-mail: bsong@ajou.ac.kr).}%
  \thanks{This work was supported by the Korea Planning \& Evaluation Institute of
    Industrial Technology (KEIT) grant funded by the Korea government (MOTIE)
    (No.~RS-2024-00448797, Development of AI-based Collision Mitigation and Avoidance System
    for Urban VRUs and Micro-mobilities).}}

\markboth
{B. Song: Dynamics-Shaped Ellipsoidal Tubes for Chance-Constrained MPC}
{B. Song: Dynamics-Shaped Ellipsoidal Tubes for Chance-Constrained MPC}

\maketitle

\begin{abstract}
  Tube-based stochastic model predictive control tightens chance constraints by a back-off
  from a probabilistic reachable set (PRS). The PRS propagates a Gaussian-mixture
  disturbance model through the error dynamics, so the tube is a superlevel set of a
  barrier read off that density, not of a family fitted to error trajectories.
  The covariance is propagated, not estimated, reducing the
  excess of predicted over true reach. The barrier scores a whole trajectory, so one
  order statistic on its worst step certifies the whole path. The density supports two
  members, a moment-matched ellipsoid and a union of ellipsoids, both with closed-form support
  functions. Since the
  level is an order statistic of measured error, a mis-specified mixture degrades tightness rather
  than coverage, which holds at confidence $1-\alpha$ for any trajectory law meeting the
  sampling assumptions, over the transient and without input saturation. The region of attraction
  (ROA) the tightening leaves separates the two: the ellipsoid is sharper and carries the bulk of
  it, while the union, not sharper, admits initial states the ellipsoid refuses.
  Since the member is chosen from the initial condition alone, both are calibrated at a shared
  budget and their ROAs certified together, recovering, in the constrained cases tested, all but
  $0.5\%$ of what a tightening given the true reach profile admits. On the
  i.i.d.\ marginal of four years of wind at six stations a moment-matched Gaussian quantile
  misses the level in all eighteen
  cells, as does a per-facet empirical one; the distribution-free joint level holds.
\end{abstract}


\input{sections/01-intro}
\input{sections/02-setup}
\input{sections/03-tube}

\input{sections/04-roa}
\input{sections/06-results}
\input{sections/07-conclusion}
\input{sections/08-appendix}

\bibliographystyle{IEEEtran}
\bibliography{refs}

\end{document}

%% file: sections/01-intro.tex
\section{Introduction}\label{sec:intro}

\PARstart{T}{ube-based} stochastic model predictive control (SMPC) enforces state chance
constraints by tightening them with a back-off computed from a \emph{probabilistic reachable set}
(PRS) of the disturbance-driven error
\cite{mesbah2016stochastic,lorenzen2017constraint,hewing2020recursively}. Classical designs assume
the disturbance law, whether a Gaussian covariance \cite{hewing2018prs,cannon2011stochastic}, a
Gaussian mixture propagated through the error dynamics exactly as it is here
\cite{ren2025gmm,engelaar2024gmm}, or a moment or ambiguity set \cite{wu2025mogp}. A robust
reachable set assumes instead that the support is bounded \cite{mayne2005robust}, and it already
shapes its tube from the dynamics: its minimal robust positively invariant set
\cite{kolmanovsky1998,rakovic2005mrpi} is generated by exactly the propagation used below and
inherits the asymmetry of that support. What follows is the distribution-free analogue of it, for a
law whose support may be unbounded. None of these holds when the
disturbance is a learned model's residual or a physical gust: the law is unknown, may be unbounded,
and, in the case that motivates this paper, is often \emph{one-sided}. A gust, a road bank, or a
residual fitted on asymmetric data pushes the error preferentially in one direction.

Distribution-free schemes answer the ``unknown law'' half of the problem: on i.i.d.\ or
exchangeable data, an order statistic of held-out samples calibrates a candidate set to a
guaranteed coverage level whatever the law \cite{wilks1941,lei2013distribution}. The scenario approach
\cite{calafiore2006scenario,campi2008exact} samples constraints rather than shaping a set and so
returns no reusable geometry to tighten with; in SMPC the set-based route appears as probabilistic
scaling of a nested family \cite{mammarella2022} and as conformal error ellipsoids
\cite{lindemann2023conformal,vogel2025conformal,vlahakis2024conformal}. None of them addresses the
\emph{shape} half. The calibrated family is fixed in advance (a scaled ellipsoid, a scaled box), and
an ellipsoid centered at the error mean is symmetric about that center, so against a one-sided
disturbance it reserves on the benign side of every facet the margin it needs on the side the
disturbance actually pushes. That margin is state space removed from the controller for no
probabilistic reason, and under limited actuation it decides whether a maneuver is feasible.

\emph{Approach.} This paper obtains the shape from the dynamics rather than from a fixed family.
A single mixture model of the \emph{disturbance} is propagated through the known error recursion
$e_{k+1}=\Ak e_k+w_k$ at the level of mixture components, by the Gaussian-sum time update
\cite{alspach1972} with standard moment-matched reduction \cite{salmond1990,runnalls2007}, so every
step's error density is a mixture whose components accumulate $\Ak^{j}\Sigma^w(\Ak^{j})^\top$ and
are therefore aligned with, and skewed like, the transient the dynamics actually produce. The tube
is a calibrated superlevel set of a barrier read off that density, and two are formed: the log
density of its moment-matched Gaussian, an ellipsoid, and the largest weighted log-component of the
mixture, exactly a \emph{union of ellipsoids}. Both have support functions in closed form in any
direction. The level, one scalar for the whole path, is fixed by an order statistic of measured
error data, so the tube covers any trajectory law meeting the sampling assumptions, and the fitted
mixture affects tightness only. That
separates it from \cite{ren2025gmm,engelaar2024gmm}, which take the fitted mixture for the law
itself, so that mis-specification costs coverage there and tightness here.

(i) \emph{Carrying the disturbance density, and not its moments.} The propagated density supplies
three things a covariance cannot. Its covariance is carried through $\Ak$ rather than fitted back
from the trajectories the law generates, which sharpens the predicted reach on every setting tried
here. It scores a whole trajectory, so the conformal device of taking the worst step certifies the
path from one order statistic, and it supplies the probability transform a moment-carrying scheme
has none of. Its shape follows the transient, which makes the second member available at all,
though the excess saved beyond the propagated covariance comes from the level rule and the
propagated mean rather than from that shape (Section~\ref{ssec:excess}). By contrast the moment
ellipsoid standard in tube MPC, whose radius follows from Chebyshev's inequality, attains coverage
while predicting several times the reach the error has, and where the constraints are active admits
no initial state at all. The guarantee proved here is confined to the transient $k\le K'$: memory in
the disturbance is handled by carrying it in the state, which restores the propagation of
Lemma~\ref{lem:prop}, but the settled law that results is periodic rather than stationary
(Section~\ref{ssec:setup4}).

(ii) \emph{A family of tubes, and the region they certify together.} Averaged over the constrained
coordinates the union of ellipsoids is not the sharper of the two sets;
it serves as a second member. The two admit different initial states, and since the member is
selected from the initial condition alone, prior to any realization of the disturbance, both may be
calibrated at a shared confidence budget and the union of their regions certified
(Proposition~\ref{prop:family}). Where the constraints are active that region attains all but a
fraction of a per cent of what a tightening handed the true reach profile admits.

Both are then put on measured data: four years of hourly wind at six Korean cities, whose error laws
differ \emph{in kind}, skewed with a station-dependent \emph{sign} and heavy-tailed. Against that
heterogeneity a moment-matched Gaussian quantile under-covers at every station and step tested,
where the distribution-free level used here holds throughout, as on this test does the jointly
calibrated conformal ellipsoid, while a per-facet empirical quantile misses in all eighteen cells
too; Section~\ref{ssec:realwind} reports the failure in full, together with what the i.i.d.\
resampling that lets Lemma~\ref{lem:prop} propagate gives up against the records driven in the
order they were measured. The construction is furthermore algebraic in $\Ak$, so a
new gain requires one re-propagation of the same measured mixture, whereas a set estimated from
error trajectories requires a fresh measurement campaign for every candidate.

\emph{Organization.} Section~\ref{sec:setup} states the problem and the two sets on which it turns:
the probabilistic reachable set in which the error must lie, and the region of attraction the
induced tightening leaves. Section~\ref{sec:tube} states the tightened program and the measures by
which a tightening is judged, then forms the tube, levels it from data, and obtains both tightenings
in closed form. Section~\ref{sec:roa} constructs the second member, establishes the bound under
which a family may be deployed at one budget, and collects the offline pipeline.
Section~\ref{sec:results} reports the numerical study: a planar benchmark against an exact grid, a
lane-keeping plant under measured wind, the same lane on a split-$\mu$ surface, one variation at a
time in each, and six stations. Section~\ref{sec:conclusion} concludes and Appendix~\ref{app:dist}
collects the disturbance models of the two vehicle examples.

%% file: sections/02-setup.tex
\section{Problem Statement}\label{sec:setup}

\subsection{System and chance constraints}\label{ssec:sys}

Consider the linear time-invariant system
\begin{equation}\label{eq:sys}
  x_{k+1} = A x_k + B u_k + w_k,
\end{equation}
with $x_k:=x(k)\in\R^n$, $u_k\in\R$, and $\{w_k\}$ drawn from an \emph{unknown} law $P_w$ that
may be skewed, multimodal and of unbounded support. Throughout, a numeric subscript is a vector
component: $x_1$ is the first entry of $x$ and $x_{1,k}$ its value at step $k$. Two running
indices appear and they count different things: $t$ is the absolute time of the closed-loop run,
at which the controller solves and applies an input, and $k$ is the step of the error law
propagated from $e(0)=0$, which is what the tube and both tightenings are indexed by. They coincide
over the transient of a run begun at $e(0)=0$, and $\kappa(t,i)$ in \eqref{eq:nmpc} is what maps
one to the other once the law has settled. The back-offs $\backoff_{j,k}$ are scalars, indexed by
facet and by step. As is standard in tube-based SMPC
\cite{cannon2011stochastic,lorenzen2017constraint,hewing2020recursively}, state and input are
decomposed as $x_k=z_k+e_k$ and $u_k=v_k+K_{\!f}e_k$:
\begin{equation}\label{eq:tube}
  z_{k+1}=Az_k+Bv_k,\quad e_{k+1}=\Ak e_k+w_k,\quad e(0)=0,
\end{equation}
where $(A,B)$ is stabilizable and $\Ak=A+BK_{\!f}$ is Schur. The error recursion \eqref{eq:tube} is
\emph{autonomous}: its law is fixed by $\Ak$ and $P_w$ alone, independent of the control, so the
tube is designed entirely offline.

\begin{assumption}[Calibration data~\cite{wilks1941,lei2013distribution}]\label{ass:data}
  $N$ measured disturbance trajectories $W^{(i)}=(w^{(i)}(0),\dots,w^{(i)}(K'{-}1))$ are available,
  i.i.d.\ across $i$ together with the trajectory the controller will meet. Their entries may be
  correlated \emph{within} a trajectory, and no moment, support or unimodality property of the law
  is assumed. Propagated through \eqref{eq:tube} from $e(0)=0$ they give error trajectories
  $E^{(i)}=(e^{(i)}(1),\dots,e^{(i)}(K'))$, and whatever data fits a model of the disturbance is
  disjoint from them. Finally $K'$ is the transient length past which the step-$k$ error law is
  treated as settled: the first step at which the propagated covariance sits within $10^{-3}$ of
  its stationary value in relative Frobenius norm, and past one hold period where the disturbance
  is held.
\end{assumption}

Two hypotheses are usually bundled at this point, and keeping them apart is what fixes the scope of
everything below. Coverage needs only the trajectory-level statement just made. The score of
Section~\ref{ssec:pathwise} is a functional of a whole trajectory, so
Proposition~\ref{prop:cal} sees one scalar per trajectory and never the dependence inside one;
this is the hypothesis \cite{vogel2025conformal} makes, and for the same reason. What it does need
is \emph{independence across trajectories} rather than exchangeability, and deliberately so:
exchangeability delivers the marginal conformal guarantee at the rank $\lceil(N+1)(1-\eta)\rceil$
\cite{vovk2005algorithmic}, with the calibration draw averaged out, whereas the statement proved
below (coverage at least $1-\eta$ with probability $1-\alpha$ over that draw) is of the
tolerance-region kind, which is not obtainable from exchangeability alone~\cite{vovk2012conditional}.
Independence \emph{across steps} is the second hypothesis, and Assumption~\ref{ass:data} does not
ask for it. It enters at one place only, the pushforward of Lemma~\ref{lem:prop}, which needs $e_k$
independent of $w_k$. It therefore governs the \emph{shape} of the tube and not its level, so what
a disturbance with memory costs is tightness and not coverage; Section~\ref{sec:tube} makes that
precise and Section~\ref{ssec:realwind} measures it on the wind records.

Over a horizon the state is subject to $J$ polytopic constraints and the input to a bound
$u_{\max}$, both at risk level $\eta\in(0,\tfrac12)$:
\begin{equation}\label{eq:cc}
  \Prob{a_j^\top x_k\le b_j\,\forall j,\,|u_k|\le u_{\max}}\ge 1-\eta,\; 1\le k\le K'.
\end{equation}
The events are joint over the $J$ facets and the input at a given step; the path-wise calibration
of Section~\ref{ssec:pathwise} delivers the stronger statement, joint over the transient as well,
and Section~\ref{ssec:cmp} keeps the two conventions apart. The input bound is
stated probabilistically, not almost surely, and it has to be: $P_w$ may
have unbounded support, $u_k=v_k+K_{\!f}e_k$ is applied without saturation,
so $\Prob{|u_k|>u_{\max}}>0$ for every $k\ge1$ whatever the nominal $v_k$. A hard input
guarantee would need either bounded disturbance support or an explicit saturation layer,
neither of which is assumed here.

\subsection{Tightening and the object to be designed}\label{ssec:tighten}

\begin{definition}[Probabilistic reachable set \cite{hewing2018prs,cannon2011stochastic}]\label{def:prs}
  A set $\tube_k\subseteq\R^n$ is a \emph{probabilistic reachable set} (PRS) at level $1-\eta$ for
  the error recursion in~\eqref{eq:tube} if $\Prob{e_k\in\tube_k}\ge1-\eta$.
\end{definition}

Given such a $\tube_k$, whose shape Definition~\ref{def:prs} leaves free, both constraints in
\eqref{eq:cc} are enforced by tightening the nominal program. The state tightening is the support
function $\backoff_{j,k}=\max\{a_j^\top e:e\in\tube_k\}$ and, because $u_k=v_k+K_{\!f}e_k$, the same set
induces an input tightening,
\begin{equation}\label{eq:inputback}
  \mathcal U_k := \big[-u_{\max}+\backoff^{u-}_k,\ u_{\max}-\backoff^{u+}_k\big],
\end{equation}
where
\begin{equation*}
    \backoff^{u+}_k := \max\{\,K_{\!f}e : e\in\tube_k\,\}, \ 
    \backoff^{u-}_k := \max\{\,-K_{\!f}e : e\in\tube_k\,\}
\end{equation*}
are one reserve on each side of the input box. A tube symmetric about the origin satisfies
$\backoff^{u+}_k=\backoff^{u-}_k$ and the pair reduces
to the familiar single reserve $\max\{|K_{\!f}e|:e\in\tube_k\}$. Tightening state facets and input bound this way is the standard tube formulation, in
robust form the Pontryagin difference of the constraint sets with the tube
\cite{chisci2001,mayne2005robust} and in stochastic form the same with a probabilistic tube
\cite{cannon2011stochastic,lorenzen2017constraint}. Both tightenings are functions of $\tube_k$
alone, the set Section~\ref{sec:tube} constructs.

Each facet is tightened on its own, so a set asymmetric in the right way leaves more of the gap
$b_j+b_{j'}$ between an opposing pair than a symmetric set covering as much
(Section~\ref{ssec:supp}). The input tightening pulls the other way: a more aggressive $K_{\!f}$
shrinks $\tube_k$ but enlarges $\backoff^{u\pm}_k$. When the error channels
have heterogeneous physical scales the tube is formed in standardized coordinates
$\tilde e=\Theta^{-1}e$, $\Theta=\operatorname{diag}(\vartheta)$ with $\vartheta$ the stationary
channel deviations; support functions map back exactly,
$\max\{a^\top e:e\in\tube\}=\max\{(\Theta a)^\top\tilde e:\Theta\tilde e\in\tube\}$. With support possibly unbounded
a robust reachable set is unavailable, so the tube covers probabilistically.

The two tightenings reach the controller as $\{\backoff_{j,k}\}$ on the state facets and
$\{\mathcal U_k\}$ on the input, one entry per step. Given them, the controller solves, at each
time $t$ over a horizon $H$, the quadratic program
\begin{subequations}\label{eq:nmpc}
  \begin{align}
    \min_{v_{0|t},\dots,v_{H-1|t}}\ &\sum_{i=0}^{H-1}\!\Big(z_{i|t}^{\top}Qz_{i|t}+Rv_{i|t}^{2}\Big)
      +z_{H|t}^{\top}Pz_{H|t} \label{eq:nmpc-cost}\\
    \text{s.t.}\ & z_{i+1|t}=Az_{i|t}+Bv_{i|t},\ z_{0|t}=z_t, \label{eq:nmpc-dyn}\\
    & a_j^{\top}z_{i|t}\le b_j-\backoff_{j,\kappa(t,i)},\ j\le J,\ 1\le i\le H,
      \label{eq:nmpc-state}\\
    & v_{i|t}\in\mathcal U_{\kappa(t,i)},\ 0\le i\le H-1. \label{eq:nmpc-input}
  \end{align}
\end{subequations}
The cost \eqref{eq:nmpc-cost} takes $Q\succeq0$, $R>0$ and $P$ the solution of the discrete-time
algebraic Riccati equation for $(A,B,Q,R)$ as terminal cost, and no terminal constraint is imposed.
Here \eqref{eq:nmpc-dyn} is the nominal half of \eqref{eq:tube}, and \eqref{eq:nmpc-state} and
\eqref{eq:nmpc-input} are the two tightenings, the only place the disturbance enters:
$\kappa(t,i)=\min(t+i,K')$ indexes the tightening by \emph{absolute} time, clamped once the error law
has settled, so that $z_{i|t}$, which predicts $z_{t+i}$, and $v_{i|t}$, the input applied at $t+i$,
each take the entry of the step whose error law it will actually meet. Everything the
disturbance contributes to \eqref{eq:nmpc} is the $J+2$ numbers per step $\{\backoff_{j,k}\}_{j=1}^{J}$
and the pair $\backoff^{u\pm}_k$; the program is otherwise the one the controller would solve with
no disturbance at all, which is why the whole scheme can be carried out offline. What that
tightening leaves the controller is a second set, and it belongs to the problem statement just as
much.

\begin{definition}[Feasible set and region of attraction
  {\cite[Sec.~3]{mayne2000constrained}}, \cite{lorenzen2017constraint}]\label{def:roa}
  Fix a tightening $\{\backoff_{j,k}\}$, $\{\backoff^{u\pm}_k\}$, a horizon $H$ and a target
  neighborhood $\Omega\ni0$. The \emph{feasible set} $\mathcal{Z}$ is the set of initial states
  from which the tightened program admits an input sequence meeting its constraints, and
  $\phi_H$ the receding-horizon law it induces. The \emph{region of attraction} $\mathcal{R}$ is
  the largest subset of $\mathcal{Z}$ positively invariant under $z^{+}=Az+B\phi_H(z)$ from which
  the closed loop enters $\Omega$ in finite time.
\end{definition}

$\mathcal{R}$ is a property of the \emph{nominal} loop: under indirect feedback $z_t$ does not
depend on the disturbance realization, so membership is deterministic once the tightening is fixed.
Where the realized state is what matters we report the closed-loop violation of \eqref{eq:cc}
alongside, since a tightening that is too small enlarges $\mathcal{R}$ precisely by failing
Definition~\ref{def:prs}. With a terminal set and cost meeting the standard hypotheses
$\mathcal{Z}$ is positively invariant and $\mathcal{R}=\mathcal{Z}$ \cite{mayne2000constrained};
the program used here carries the cost but no terminal set, so that identity is unavailable and the
horizon has to be long enough instead \cite{boccia2014}, with $\mathcal{R}$ measured rather than
inherited, over a finite run and on a grid of the slice reported. The two definitions are not
alternatives: a tube enters the program only through the tightening it induces, and
Definition~\ref{def:roa} is what remains once that tightening is applied, so a set may satisfy
Definition~\ref{def:prs} exactly and leave no region whatsoever.

%% file: sections/03-tube.tex
\section{Dynamics-Shaped Tube and the Tightened Controller}\label{sec:tube}

The two tightenings of Section~\ref{ssec:tighten} come from a tube, a superlevel set of the step-$k$
error density. Rather than fit that density separately at each step, we model the \emph{disturbance}
once and propagate it through the known dynamics; the propagation is exact at the level of mixture
components, so one measured disturbance set supplies every step of the horizon and every candidate
feedback gain. What data then fixes is one scalar per step, at a level that holds whatever the
disturbance law may be, and both tightenings of \eqref{eq:nmpc} follow from the set in closed form.
Everything proved here is over the transient $k\le K'$; Section~\ref{ssec:pathwise} treats longer
horizons separately and more weakly.

\subsection{Admissibility and recursive feasibility}\label{ssec:controller}

The controller applies $u_t=v^\star_{0|t}+K_{\!f}e_t$, the solution of \eqref{eq:nmpc} plus the
feedback term, with $e_t=x_t-z_t$ measured online and the nominal state advancing by
\eqref{eq:tube}: $z_{0|t}$ is its own prediction from the previous step and is never re-initialized
at the measurement. This is the \emph{indirect feedback} initialization of
\cite{hewing2020recursively}, under which the disturbance enters only the cost; the alternative
$z_{0|t}=x_t$ makes feasibility a probabilistic event and needs a first-step constraint on a robust
control invariant set to restore it \cite{lorenzen2017constraint}.

Whether a tube is the right one is a separate question from whether the loop it is put in behaves as
the construction assumes, and the second comes first: it is a property of the run rather than of a
set. Fix a tightening, run \eqref{eq:nmpc} in closed loop for $T$ steps
from $z_0$, and call step $t$ \emph{infeasible} if \eqref{eq:nmpc-dyn}--\eqref{eq:nmpc-input} admit
no $(v_{0|t},\dots,v_{H-1|t})$ at $z_{0|t}=z_t$, and \emph{saturated} if $u_t$ falls outside
$[-u_{\max},u_{\max}]$. Over $N_{\rm run}$ such runs,
\begin{equation*}
  \begin{aligned}
    \nu_{\mathrm{inf}}&=\frac1T\sum_{t<T}\mathbf 1\{z_t\notin\mathcal Z\},\\
    \nu_{\mathrm{sat}}&=\frac1{N_{\rm run}T}\sum_{r\le N_{\rm run}}\sum_{t<T}
      \mathbf 1\{|u^{(r)}_t|>u_{\max}\},
  \end{aligned}
\end{equation*}
and the runs are \emph{admissible} when both vanish. The run index survives in one and not the
other: $z_t$ carries no dependence on the disturbance realization, so infeasibility is decided by
$z_0$ and the tightening alone and is identical on every run, whereas saturation turns on $e_t$ and
Theorem~\ref{thm:deploy} keeps it off only on $\{e_t\in\tube_{\min(t,K')}\}$. Together the two are the
hypothesis under which \eqref{eq:tube} is the recursion the loop runs: given a solved program and an
input applied unclipped, $e_{t+1}=\Ak e_t+w_t$ holds exactly and independently of the control, which
is what makes Definition~\ref{def:prs} a statement about the closed loop and not only about the
error law. An inadmissible run leaves every set-level measure without a hypothesis.

A real actuator clips, and then the applied input is no longer $v^\star_{0|t}+K_{\!f}e_t$: the error
acquires a dependence on the control that Lemma~\ref{lem:prop} does not model, and the tube stays a
PRS for the modeled error while ceasing to be one for the realized error. What is lost is the
chance-constraint statement, not Definition~\ref{def:recfeas}. Hence $\nu_{\mathrm{sat}}$ is reported
rather than assumed away, and the input bound is tightened as a reserve on $K_{\!f}e_t$ in
\eqref{eq:inputback} rather than left to a saturation block downstream.

\begin{definition}[Recursive feasibility {\cite[Sec.~3]{mayne2000constrained}},
  \cite{lorenzen2017constraint}]\label{def:recfeas}
  The tightened program \eqref{eq:nmpc} is \emph{recursively feasible} if its feasibility at time
  $t$ implies its feasibility at $t+1$, whatever $w_t$ turns out to be.
\end{definition}

Under indirect feedback $z_{t+1}$ is fixed by $z_t$ and $v^\star_{0|t}$, so the property turns
entirely on the tightening, which decides one half of it. The candidate obtained by
shifting the solution at $t$ satisfies, on the $H-1$
steps it inherits, exactly the constraints it satisfied at $t$, provided the tightening asks no more
of a given physical instant seen from $t+1$ than it did seen from $t$; indexing by absolute time,
as $\kappa(t,i)$ does, meets that condition with equality. What the shifted candidate does not
supply is its own last input: the horizon at $t+1$ reaches one physical step further, and an input
$v_{H-1|t+1}$ holding $z_{H|t+1}$ inside the tightened facets has to exist. A terminal set would
supply it, positively invariant for \eqref{eq:nmpc-dyn} under the terminal law and admissible for
\eqref{eq:nmpc-state}--\eqref{eq:nmpc-input} at the settled back-offs
\cite[Assum.~1]{hewing2020recursively}, a maximal output admissible set computed as such
\cite{gilbert1991}; \eqref{eq:nmpc} carries none, so indexing by absolute time
removes the tightening as an obstruction to Definition~\ref{def:recfeas} without establishing the
property; the horizon has to be long enough instead \cite{boccia2014}, and $\nu_{\mathrm{inf}}$
reports whether it was. In this respect the runs of Section~\ref{sec:results} are verified rather
than certified. Definition~\ref{def:recfeas} does not address the first solve, and a run may begin
at a $z_0$ the tightening does not admit. When \eqref{eq:nmpc} has no solution the controller
applies $v^\star_{0|t}=0$, so the input reduces to $u_t=K_{\!f}e_t$; the step is counted in
$\nu_{\mathrm{inf}}$ and Theorem~\ref{thm:deploy} claims nothing about it. No slack variable is
introduced and no relaxed tightening is re-solved.

\subsection{Disturbance mixture and propagation}\label{ssec:prop}\label{ssec:wmix}

The disturbance density is represented by a Gaussian mixture
\begin{equation}\label{eq:wmix}
  \hat P_{w}=\sum_{l=1}^{L}\pi_l\,\N(\mu_l,\Sigma^w_l),
\end{equation}
obtained by a direct fit to measured disturbance samples, an EM mixture selected by BIC
here. Smoothing enters after propagation rather than before it, at the level of the
error: the barrier introduced in Section~\ref{ssec:barrier} is formed from the propagated law
convolved with $\N(0,\tau^2D_k)$, where $D_k$ is the diagonal part of the covariance the propagation
gives $e_k$, so that every marginal is widened by the same factor $\sqrt{1+\tau^2}$ at every step.
The scale has to move with the step: a fixed width is negligible against a settled error law and
not against an early one, and the region of attraction is decided by the early steps. On the
lane-keeping plant a step-independent $\tau^2I$ inflates the $k{=}1$ lateral back-off nearly threefold while
moving the settled step by a fraction of a per cent. Since $D_k$ comes from the propagated model and not from
the error data, nothing in Proposition~\ref{prop:cal} depends on it. Equation \eqref{eq:wmix} is the
only density estimated from data. Because
the pushforward closes on the mixture family, one step of it is a rule on the components and its
$k$-fold iterate is available in closed form; the only quantity that has to be approximated is the
component count.

\begin{lemma}[Mixture pushforward; Gaussian-sum time update
  {\cite[Sec.~III]{alspach1972}}, {\cite[Ch.~8]{andersonmoore1979}}]\label{lem:prop}
  If $e_k\sim\sum_i\omega_i\N(g_i,\Sigma_i)$ and $w_k\sim\hat P_w$ are independent, then
  $e_{k+1}=\Ak e_k+w_k$ has law
  $\sum_{i,l}\omega_i\pi_l\,\N(\Ak g_i+\mu_l,\ \Ak\Sigma_i\Ak^\top+\Sigma^w_l)$.
  The statement uses no property of $\Ak$, so a step-dependent $\Ak$ is covered verbatim.
\end{lemma}

Iterating Lemma~\ref{lem:prop} from $e(0)=0$ gives the step-$k$ law exactly, indexed by the label
sequence $\iota=(l_0,\dots,l_{k-1})$:
\begin{equation}\label{eq:exactmix}
  \begin{aligned}
    \omega_\iota&=\textstyle\prod_j\pi_{l_j},\qquad
    g_\iota=\textstyle\sum_{j=0}^{k-1}\Ak^{j}\mu_{l_{k-1-j}},\\
    \Sigma_\iota&=\textstyle\sum_{j=0}^{k-1}\Ak^{j}\Sigma^w_{l_{k-1-j}}(\Ak^{j})^\top .
  \end{aligned}
\end{equation}
The index reversal is the delay ordering, since $e_k=\sum_{j<k}\Ak^{j}w_{k-1-j}$ by \eqref{eq:tube},
with $w_{k-1}$ entering undelayed and $w(0)$ carrying $\Ak^{k-1}$. As the count $L^k$ grows
geometrically, components are merged by moment matching to a fixed budget $m$, following standard
Gaussian-mixture reduction \cite{salmond1990,runnalls2007}, in which the lowest-weight component is
merged into its nearest neighbor and the first two moments are matched. The deployed representation
is accordingly
\begin{equation}\label{eq:mix}
  \hat p_{\tau,k}(e)=\sum_{i=1}^{m}\omega_i^{(k)}\N\!\big(e;g_i^{(k)},\Sigma_i^{(k)}\big),\;
  \Sigma_i^{(k)}\succeq\tau^2D_k,
\end{equation}
which is an \emph{approximation} of the exact pushforward whenever the budget binds. Merging adds
spread-of-means terms and therefore inflates each merged covariance, at a price
Proposition~\ref{prop:cal} settles below.

The budget is consequently not an accuracy parameter to be raised without limit, and it is not a
tightness knob either. It cannot reach the ellipsoid member of Section~\ref{ssec:barrier} at all,
since moment-matched reduction
preserves the first two moments and $\bar\Sigma_k$ of \eqref{eq:gausscov} is therefore the same
at every budget. For the union member of Section~\ref{sec:roa} neither tightness nor the region is
monotone in $m$, because
the level is recalibrated to whatever barrier the reduction produces: a coarser mixture may yield a
tighter set at the same coverage than a finer one, and on the benchmarks of
Section~\ref{sec:results} it does. Merging discards everything beyond the first two moments of the
pair, flattening the skew that the absorbed spread of means carried: a coarse budget hands the
order statistic a smoother, fatter barrier and the level it returns sits low on it, while a fine
budget hands it a barrier that resolves every mode and the level climbs to cover the thinnest one.
The budget is therefore selected on the region, which is the quantity the union member contributes,
and the coarse end of the range is preferable, as the sweep of Section~\ref{ssec:sens}
measures. Coverage is untouched throughout, as Proposition~\ref{prop:cal}
requires of any budget; what the choice consumes is a multiplicity, the regions it is read off
being computed at levels calibrated on the same sample (Table~\ref{tab:protocol}). We fix $m=10$
for both examples.

Components whose weight falls below $10^{-8}$ under \eqref{eq:exactmix} are dropped rather than
merged; the discarded mass is bounded by that threshold times the component count and is immaterial
at the budgets used here, but it constitutes a deletion rather than a moment-matched reduction. The
budget $m$ bounds the members of the union only from above, since by \eqref{eq:union} a component
contributes an ellipsoid only when its weighted log-component reaches the level; the number of
members is thus at most
$\min(L^k,m)$. The shape mechanism survives the reduction in kind. Each covariance accumulates
$\Ak^{j}\Sigma^w(\Ak^{j})^\top$, so the components stretch along the directions the transient
amplifies; that separates the tube from an isotropic set (Remark~\ref{rem:balls}) but not from a
fitted ellipsoid, which is anisotropic by design. Each mean accumulates $\Ak^{j}\mu_l$, so a
one-sided disturbance leaves them unequal about the origin, which no set symmetric about its
center can represent. It is the second property the comparison rests on.

\subsection{Barrier, tube and distribution-free level}\label{ssec:barrier}\label{ssec:cover}

The propagated law in~\eqref{eq:mix} is a mixture, and a set has to be read off it. The reading taken
here, and the one Section~\ref{sec:roa} generalizes, is a superlevel set of a log density: writing
$h^{(k)}$ for that density and $c_k$ for a level,
\begin{equation}\label{eq:tubedef}
  \tube_k=\{e:h^{(k)}(e)\ge c_k\}.
\end{equation}
This section takes $h^{(k)}$ to be the log density of the moment-matched Gaussian of
\eqref{eq:mix}, whose mean and covariance are those of the mixture itself,
\begin{subequations}\label{eq:gaussmember}
  \begin{gather}
    h^{(k)}(e)=\log\N\big(e;\bar g_k,\bar\Sigma_k\big),\quad
      \bar g_k=\textstyle\sum_i\omega^{(k)}_ig^{(k)}_i, \label{eq:gaussmean}\\
    \bar\Sigma_k=\textstyle\sum_i\omega^{(k)}_i\big(\Sigma^{(k)}_i
      +(g^{(k)}_i-\bar g_k)(g^{(k)}_i-\bar g_k)^\top\big), \label{eq:gausscov}
  \end{gather}
\end{subequations}
so that \eqref{eq:tubedef} is the single ellipsoid
\begin{equation}\label{eq:ellmember}
  \tube_k=\big\{e:(e-\bar g_k)^\top\bar\Sigma_k^{-1}(e-\bar g_k)\le\chi(c_k)\big\},
\end{equation}
where $\chi(c)=-2c-\log\big((2\pi)^n\det\bar\Sigma_k\big)$ is the squared radius the level $c$
leaves. This differs twice over from a covariance fitted to error samples: it is carried by
Lemma~\ref{lem:prop} rather than estimated from the trajectories the law generates, and the
\emph{mean} is carried with it, $\bar g_k$ being whatever the propagation makes it rather than the
origin, which matters as soon as the disturbance is one-signed in a channel. One scalar per step
remains, the level $c_k$, and it is fixed not by the fitted model but by an order statistic of
measured data.

\begin{proposition}[Calibrated level \cite{wilks1941,lei2013distribution}]\label{prop:cal}
  Let $S$ be a real-valued score fixed independently of the calibration data, and let
  $q_{(1)}\le\cdots\le q_{(N)}$ order its values on $N$ i.i.d.\ draws of the object it scores, from
  an \emph{arbitrary} law (Assumption~\ref{ass:data}): a step-$k$ error under \eqref{eq:cal} below,
  a whole trajectory under \eqref{eq:jointinv}. With $c_k:=q_{(r)}$,
  \begin{equation}\label{eq:cal}
    r=\max\{r\ge1:\Prob{\mathrm{Bin}(N,\eta)\le r-1}\le\alpha\},
  \end{equation}
  the set $\{S\ge c_k\}$ carries at least $1-\eta$ of that law with probability at least $1-\alpha$
  over the draw of the samples. Taking $S=h^{(k)}$ makes $\tube_k=\{h^{(k)}\ge c_k\}$ a PRS at
  level $1-\eta$ in the sense of Definition~\ref{def:prs}.
\end{proposition}

The argument is a Wilks tolerance region. It shares its order statistic with split conformal
prediction and its per-step conditioning with the Mondrian variant, but states coverage at
confidence $1-\alpha$ over the calibration draw rather than marginally over it, which is why
\eqref{eq:cal} takes the binomial rank rather than $\lceil(N+1)(1-\eta)\rceil$. All it requires is
that $S$ be fixed independently of the calibration sample, so it applies verbatim
to the barrier Section~\ref{sec:roa} puts in its place and to the path score of
Section~\ref{ssec:pathwise}. It therefore holds for any trajectory law satisfying
Assumption~\ref{ass:data} and, which is
essential to the scheme, is independent of the quality of the fitted mixture \eqref{eq:wmix}: a
mis-specified disturbance model yields a differently shaped tube rather than one that stops covering. Applying \eqref{eq:cal} separately at each of the $K'$
transient steps, at the per-event level $\alpha/K'$, renders those per-step guarantees
\emph{simultaneously} valid at confidence $1-\alpha$ by Boole's inequality. That makes the
\emph{confidence} simultaneous and not the risk, so it remains a per-step guarantee, and it is not
the one deployed here: Section~\ref{ssec:pathwise} calibrates a single level for the whole path
instead, and Section~\ref{ssec:cov} reports what the per-step rule does when it is read over a
path.

\subsection{Exact support functions}\label{ssec:supp}

Both tightenings in \eqref{eq:nmpc} are support functions of $\tube_k$, and for an ellipsoid each
is available in closed form, so the tightenings the controller reads are computed rather than
optimized and no set is represented online. Theorem~\ref{thm:deploy} gives both for the member of
\eqref{eq:ellmember}, and Section~\ref{ssec:union} extends them to a union at no cost in form.

\begin{theorem}[Closed-form state and input tightening]\label{thm:deploy}
  Let $c_k$ be the level of $h^{(k)}$ from \eqref{eq:cal}. On the confidence event of
  Proposition~\ref{prop:cal}, $\tube_k$ of \eqref{eq:ellmember} is a PRS at level $1-\eta$, and
  \begin{align}
    \backoff_{j,k}&=a_j^\top\bar g_k+\sqrt{\chi(c_k)}\,\sqrt{a_j^\top\bar\Sigma_k a_j},
      \label{eq:deploy}\\
    \backoff^{u\pm}_k&=\pm K_{\!f}\bar g_k
      +\sqrt{\chi(c_k)}\,\sqrt{K_{\!f}\bar\Sigma_k K_{\!f}^\top}
      \label{eq:deployu}
  \end{align}
  are exact, not bounds, for the state facet $a_j$ and for the two input reserves
  \eqref{eq:inputback}.
  Fix $1\le k\le K'$. If the nominal problem \eqref{eq:nmpc} tightened by
  \eqref{eq:deploy}--\eqref{eq:deployu} is feasible at $t=k-1$ and at $t=k$, then the state
  constraints and the input bound hold \emph{jointly} on $\{e_k\in\tube_k\}$, so the closed loop
  satisfies \eqref{eq:cc} at step $k$.
\end{theorem}
\begin{proof}
  The first claim is Proposition~\ref{prop:cal} applied to the statistic $h^{(k)}$. For the second,
  $\max\{a^\top e:e\in\tube_k\}=a^\top\bar g_k+\sqrt{\chi(c_k)}\sqrt{a^\top\bar\Sigma_ka}$ by
  Cauchy--Schwarz in the $\bar\Sigma_k^{1/2}$ metric; \eqref{eq:deployu} applies this to $+K_{\!f}$
  and to $-K_{\!f}$ separately, which is what keeps the two reserves of \eqref{eq:inputback}
  distinct. For the third, the two hypotheses supply the two halves. The solve at $t=k-1$ imposes
  \eqref{eq:nmpc-state} on its first predicted step $z_{1|k-1}$, which under indirect feedback is
  the realized nominal state $z_k$, at the entry $\kappa(k-1,1)=\min(k,K')=k$; hence
  $a_j^\top z_k\le b_j-\backoff_{j,k}$ for every $j$. The solve at $t=k$ imposes
  \eqref{eq:nmpc-input} on $v_{0|k}=v_k$, hence $v_k\in\mathcal U_k$. On $\{e_k\in\tube_k\}$ the
  first gives $a_j^\top x_k=a_j^\top z_k+a_j^\top e_k\le b_j$ for every $j$, and the second gives
  $u_k=v_k+K_{\!f}e_k\le(u_{\max}-\backoff^{u+}_k)+\backoff^{u+}_k=u_{\max}$ above and
  $u_k\ge(-u_{\max}+\backoff^{u-}_k)-\backoff^{u-}_k=-u_{\max}$ below, so $|u_k|\le u_{\max}$;
  all of them hold on the one event $\{e_k\in\tube_k\}$, whose probability is at least $1-\eta$,
  which is the joint statement \eqref{eq:cc}.
\end{proof}

The two hypotheses are not one. Since \eqref{eq:nmpc-state} constrains the predicted steps
$i\ge1$ only, a program feasible at $t=k$ says nothing about $z_k$ itself, and the bound on $z_k$
the proof needs is the one the previous solve imposed; the step $k=0$ carries no such predecessor
and is excluded for that reason, which is also why Section~\ref{ssec:roa1} admits initial states
lying outside the constraint box. A run whose solves all succeed meets both hypotheses at every
$k\ge1$, as Section~\ref{ssec:adm} verifies. Being algebraic in the propagated parameters,
\eqref{eq:deploy} and \eqref{eq:deployu} involve no state-space grid and no pass over the
calibration sample, which is what renders a sweep over candidate gains practical and is the respect in which
this tube is cheaper to carry than a polytopic one, whose facet count is what a scheduled design
has to trade against \cite{rakovic2005mrpi}. One consequence matters for the comparisons of
Section~\ref{sec:results}: an opposing facet pair removes from the controller the \emph{sum}
$\backoff^{+}+\backoff^{-}$ rather than either back-off alone, and for the ellipsoid
\eqref{eq:ellmember} the mean shifts that pair without shrinking it. A set pinned to the origin, as
the moment ellipsoid of \cite{hewing2020recursively} is, gives up even that shift, and shrinking
the sum needs a set that is not centrally symmetric at all, which is what Section~\ref{sec:roa}
builds.

\begin{remark}[Bounded-support special case]\label{rem:mrpi}
  The robust setting is the bounded-support limit of this scheme. If $P_w$ is supported on a
  compact set $\Wset$, the minimal robust positively invariant set
  \cite{kolmanovsky1998,rakovic2005mrpi} is the Minkowski sum
  $\Ak^{0}\Wset\oplus\Ak^{1}\Wset\oplus\cdots$ of the images $\Ak^{j}\Wset=\{\Ak^{j}w:w\in\Wset\}$,
  which is generated by exactly the propagation of
  Lemma~\ref{lem:prop} applied to sets rather than to densities; it is asymmetric whenever $\Wset$
  is, and it likewise admits a closed-form support function. What it requires, and what
  \eqref{eq:cc} does not provide, is that $\Wset$ be bounded and known. The tube formed above and carried at the
  level \eqref{eq:cal} is the distribution-free, unbounded-support analogue, resting on the same
  dynamics-shaped propagation but leveled by data instead of by a support set.
\end{remark}
\subsection{From pointwise to path-wise guarantees}\label{ssec:pathwise}

Proposition~\ref{prop:cal} places each $e_k$ in its tube \emph{marginally}, which is what the
chance constraint \eqref{eq:cc} asks for. It is not, however, what a tube is usually taken to mean,
since the probability that the \emph{whole} error path stays inside is far smaller. On the benchmark
of Section~\ref{sec:results} a per-step $0.95$ tube retains the path only $0.725$ of the time over
$K'=11$ steps, a maneuver-level failure rate of $27.5\%$ standing behind an instantaneous one of
$5\%$.

\emph{Over the transient.} One device closes the gap at no cost to the closed-form machinery: score
a whole trajectory by its worst step, then apply \eqref{eq:cal} once to that scalar. It is how
conformal prediction lifts a per-step region to a joint-in-time one, and it is what the conformal
SMPC schemes deploy \cite{vlahakis2024conformal,vogel2025conformal}. There the per-step region is an
ellipsoid $\{e:e^\top\hat\Sigma_k^{-1}e\le q^2\}$ on a covariance estimated from one half of the
error samples, the score is $\max_{k}\|\hat\Sigma_k^{-1/2}e_k\|_2$, and one quantile $q$ of that
score over the other half serves the whole horizon. The set is pinned to the origin: the released
score subtracts no mean, so a displaced error law costs it on both facets at once. The whitening $\hat\Sigma_k^{-1/2}$ does
essential work: it puts the per-step scores on a common scale, so that a single threshold does not
over-tighten whichever step is most concentrated.

{\tightdisplays
A set that is not an ellipsoid has no whitening to appeal to, and the barrier values $h^{(k)}$ are
not commensurate across $k$. Their probability transform
$F_k(x):=\Prob{h^{(k)}(e_k)\le x}$ is, and the worst step of it,
\begin{equation}\label{eq:rank}
  s:=\min_{k\le K'}F_k\big(h^{(k)}(e_k)\big),
\end{equation}
is uniform in $k$ by design. Applying \eqref{eq:cal} once to $s$ returns a single level
$\lambda$ (distinct from the smoothing scale $\tau$ of \eqref{eq:mix}), and the per-step levels
and their joint guarantee are
\begin{equation}\label{eq:rankcal}
  c_k=F_k^{-1}(\lambda),\quad
  \Prob{e_k\in\tube_k\ \forall k\le K'}\ge1-\eta
\end{equation}}%
at confidence $1-\alpha$, because $\{s\ge\lambda\}$ \emph{is} the event that every $e_k$ lies in its
tube; and each set remains a union of ellipsoids, so \eqref{eq:deploy} and \eqref{eq:deployu} apply
verbatim at level $c_k$. No additional data are required by \eqref{eq:rank}, since the propagated
density of Lemma~\ref{lem:prop} supplies $F_k$: it may be estimated from a split of the calibration
sample or evaluated under $\hat p_{\tau,k}$ itself. The split estimate is the sharper of the two
when the sample is large relative to $K'$ and saturates at its resolution when it is not, which
calibration trajectories attaining $\min_kF_k=0$ in non-negligible share reveal; a scheme carrying
only moments has no $F_k$ to offer and is confined to it.

Coverage does not depend on any of this. Any per-step score fixed independently of the calibration
trajectories yields a joint guarantee at the demanded level, and the simplest is an additive offset
from reference levels $\{c^{\mathrm r}_k\}$: with $\xi=\min_{k\le K'}[h^{(k)}(e_k)-c^{\mathrm r}_k]$
and $\Delta c=\xi_{(r)}$ from \eqref{eq:cal},
\begin{equation}\label{eq:jointinv}
  \Prob{\,e_k\in\{h^{(k)}\ge c^{\mathrm r}_k+\Delta c\}\ \ \forall k\le K'\,}\ \ge\ 1-\eta,
\end{equation}
again at confidence $1-\alpha$ over the calibration draw. Taking $c^{\mathrm r}_k\equiv0$ leaves one
common level on the log density, fixed before any data is seen, so \eqref{eq:cal} is applied once to
$\min_{k}h^{(k)}(e_k)$ and no reference sample is needed.

Efficiency does depend on it, and not in the direction the argument for \eqref{eq:rank} suggests.
Over the three examples of Section~\ref{sec:results} and both members, the transform predicts a
larger reach than the common level in all six comparisons, and it loses the region with them,
$0.707$ against $0.728$ on the planar plant; Section~\ref{ssec:excess} reports the figures and
the third rule beside them. Commensurability is what lets a single threshold be applied at all; it does not follow that
the probability scale is the one to be commensurate on, and on these plants the density scale is the
better of the two. The construction deployed in Section~\ref{sec:results} is therefore
\eqref{eq:jointinv} at $c^{\mathrm r}_k\equiv0$, with \eqref{eq:rankcal} reported beside it.

\emph{Beyond the transient.} For horizons past $K'$ a block-hazard statistic bounds the exit
probability with no model and no drift argument. It asks only that the tube be fixed before the
trajectories it is tested on and that the settled law be stationary, a hypothesis
Section~\ref{ssec:setup4} shows a held disturbance can fail.

\begin{proposition}[Any-horizon exit bound]\label{prop:blockhaz}
  Let the tubes $\{\tube_k\}_{k\le K'}$ be fixed independently of $N$ i.i.d.\ measured trajectories
  from $e(0)=0$ of length at least $K'{+}L_{\mathrm b}$, with $\tube_k:=\tube_{K'}$ past the
  transient, and set
  $\Xi^{(i)}_{\rm tr}=\mathbf 1\{\exists k\le K':e^{(i)}_k\notin\tube_k\}$ and
  $\Xi^{(i)}_{\rm b}=\mathbf 1\{\exists k\in\mathcal B:e^{(i)}_k\notin\tube_{K'}\}$ for one block
  $\mathcal B$ of $L_{\mathrm b}$ consecutive steps per trajectory in the settled regime, where the
  error law is taken stationary. With
  $\bar p_{\rm tr},\bar p_{\rm b}$ the Clopper--Pearson \cite{clopper1934} upper limits at level
  $1-\alpha/2$ each, and writing
  $P_{\mathrm{exit}}(K,e(0))=\Prob{\exists k\le K:\ e_k\notin\tube_k}$ for a trajectory started at
  $e(0)$, with probability at least $1-\alpha$, for every $K\ge K'$,
  \begin{equation}\label{eq:blockhaz}
    P_{\mathrm{exit}}(K,e(0))\ \le\ \bar p_{\rm tr}
      +\big\lceil(K-K')/L_{\mathrm b}\big\rceil\,\bar p_{\rm b} .
  \end{equation}
\end{proposition}
\begin{proof}
  Exit by $K$ is contained in the union of exit by $K'$ and exit within the
  $\lceil(K-K')/L_{\mathrm b}\rceil$ blocks of length $L_{\mathrm b}$ covering $(K',K]$; under stationarity past the settling
  index each such block-exit event has the law of $\Xi^{(i)}_{\rm b}$, and Boole's inequality tolerates
  their dependence, so the one designated block suffices; pooled blocks would be dependent. The
  indicators are i.i.d.\ across trajectories and the tubes are fixed with respect to
  them, so both binomial limits hold simultaneously at confidence $1-\alpha$.
\end{proof}

Two independent measured samples therefore enter the offline pipeline, one fixing the level and one
the exit indicators, so that each is computed on data independent of the set it tests; a third is
needed only where \eqref{eq:jointinv} is run at reference levels that are themselves estimated,
which the deployed choice $c^{\mathrm r}_k\equiv0$ is not. When \eqref{eq:jointinv} and
\eqref{eq:blockhaz} are claimed together their confidence events combine to $1-2\alpha$. The
classical supermartingale (Kushner-type) bound \cite{kushner1967stochastic,cosner2023robust}
accumulates a per-step drift term and so saturates at one long before the horizons over which
Section~\ref{sec:results} verifies \eqref{eq:blockhaz}.

%% file: sections/04-roa.tex
\section{Region of Attraction}\label{sec:roa}

Section~\ref{sec:tube} reads one set off the propagated density: the ellipsoid
\eqref{eq:ellmember}, leveled by \eqref{eq:cal}. It is not the only set that density supports, and
the region of attraction of Definition~\ref{def:roa} is the measure on which the two differ. This
section builds a second set from the same density: because each is a PRS on its own, a controller
may deploy whichever of them admits the initial state it is given, and the region it certifies is
the union of the two. Throughout, $\mathcal{R}$ is measured at a fixed $H$, $T$ and target
neighborhood; since the tightening is the only thing in \eqref{eq:nmpc} that distinguishes one tube
from another, the set of states from which the program can be solved compares tightenings under one
controller rather than measuring the plant.

\subsection{A second set from the same density}\label{ssec:union}

The moment matching of \eqref{eq:gaussmember} throws away everything in the propagated law except
its first two moments. A barrier read off the components themselves keeps their arrangement. With
$h^{(k)}$ the largest weighted log-component of \eqref{eq:mix},
\begin{equation}\label{eq:union}
  \begin{gathered}
    h^{(k)}(e)=\max_i\big[\log\omega_i^{(k)}+\log\N(e;g_i^{(k)},\Sigma_i^{(k)})\big],\\
    \tube_k=\bigcup_i \mathcal E_i(c_k),\\
    \mathcal E_i(c)=\{e:(e-g_i)^\top\Sigma_i^{-1}(e-g_i)\le\chi_i(c)\},
  \end{gathered}
\end{equation}
where the step index is suppressed after the first line, $\omega_i,g_i,\Sigma_i$ abbreviating
$\omega^{(k)}_i,g^{(k)}_i,\Sigma^{(k)}_i$ of \eqref{eq:mix}, and with
$\chi_i(c)=2\big(\log\omega_i-\tfrac12\log((2\pi)^n\det\Sigma_i)-c\big)$ and $\mathcal E_i=\emptyset$
when $\chi_i<0$: the superlevel sets of a max-of-components barrier are \emph{exactly} unions of
ellipsoids, for arbitrary component shapes. The barrier is not the mixture log-density but a
piecewise-quadratic lower bound of it, $\max_i\log\omega_i\N_i\le\log\sum_i\omega_i\N_i$, and it is
taken for that reason: where components overlap, the density's own superlevel set strictly contains
the union above and has no piecewise-quadratic boundary to read a support function off. Nothing
else changes. The level is still \eqref{eq:cal}, which asks
only that $h^{(k)}$ be fixed independently of the calibration sample, and
Theorem~\ref{thm:deploy} still gives both tightenings in closed form: the support function of a
finite union is the maximum of the members', so \eqref{eq:deploy} and \eqref{eq:deployu} become
\begin{align}
  \backoff_{j,k}&=\max_i\Big(a_j^\top g_i+\sqrt{\chi_i(c_k)}\,\sqrt{a_j^\top\Sigma_i a_j}\Big),
    \label{eq:deployuni}\\
  \backoff^{u\pm}_k&=\max_i\Big(\pm K_{\!f}g_i
    +\sqrt{\chi_i(c_k)}\,\sqrt{K_{\!f}\Sigma_i K_{\!f}^\top}\Big),
    \label{eq:deployuniu}
\end{align}
the maxima ranging over the non-empty members $\{i:\chi_i(c_k)\ge0\}$. Both remain exact, and both
remain $O(m)$ in the merge budget, with no state-space grid behind them.

The union possesses the one property the ellipsoid cannot. An ellipsoid is centrally
symmetric, so by Section~\ref{ssec:supp} an opposing facet pair removes from it
$2\sqrt{\chi(c_k)}\sqrt{a^\top\bar\Sigma_ka}$ whatever its center. A union is not, and
\eqref{eq:deployuni} can therefore charge the two facets differently: by \eqref{eq:exactmix} the
propagated components inherit the imbalance of $\{\mu_l\}$, so the sum
$\backoff^{+}+\backoff^{-}$ can be smaller even where the back-off on the pushed facet is
\emph{larger}. The same asymmetry reaches the input box, where \eqref{eq:deployuniu} gives two
different reserves and \eqref{eq:inputback} keeps them apart.

\begin{remark}[Relation to the union-of-balls case]\label{rem:balls}
  With $\Sigma_i=\tau^2I$ the members are balls of radius $\tau\sqrt{\chi_i}$ and
  \eqref{eq:deployuni} reduces to $\max_i(a_j^\top g_i+\tau\sqrt{\chi_i}\,\|a_j\|)$. The isotropic case is thus a
  special case of \eqref{eq:deployuni}; it is also what a kernel density on error samples produces,
  and it carries neither the anisotropy nor the asymmetry of \eqref{eq:exactmix}.
\end{remark}

\subsection{The region of a family of tubes}\label{ssec:family}

Neither set dominates the other. The union reaches further in the directions its low-weight
components occupy and less far in the rest, so the two tightened programs are not nested: each
admits initial states the other refuses, and Section~\ref{sec:results} finds the two differences of
the same order. That is no reason to choose between them. Definition~\ref{def:prs} is a property of
a set and both sets have it; Definition~\ref{def:roa} is a property of a tightening and each has its
own. A state admitted by either is a state from which some tightening with the demanded coverage
keeps the loop feasible and drives it home, and a controller may use that fact under one condition.

\begin{proposition}[Region of a family]\label{prop:family}
  Let $\tube^{(1)},\dots,\tube^{(M)}$ be tubes, each formed and leveled as above on the same
  calibration sample at confidence $1-\alpha/M$, and let $\mathcal R^{(1)},\dots,\mathcal R^{(M)}$
  be their regions of Definition~\ref{def:roa}. Let the deployed member be selected by any rule
  $\sigma(z_0)$ that depends on the nominal initial state alone. Then, with probability at least
  $1-\alpha$ over the calibration draw, every member is a PRS at level $1-\eta$ simultaneously,
  and the closed loop started from any
  \begin{equation}\label{eq:family}
    z_0\in\bigcup_{d=1}^{M}\mathcal R^{(d)},\qquad
    \sigma(z_0)\in\{d:z_0\in\mathcal R^{(d)}\},
  \end{equation}
  satisfies \eqref{eq:cc} at every step $1\le k\le K'$ and reaches $\Omega$ in finite time.
\end{proposition}
\begin{proof}
  Each member meets Proposition~\ref{prop:cal} at confidence $1-\alpha/M$, so by Boole's
  inequality all $M$ meet it at once with probability at least $1-\alpha$. On that event, fix $z_0$ in the
  union and let $d=\sigma(z_0)$, which \eqref{eq:family} places in $\mathcal R^{(d)}$. The
  selection reads $z_0$ and nothing else, so it is deterministic and independent of the
  disturbance; conditional on it the deployed tightening is the one $\tube^{(d)}$ was calibrated to
  give, and Theorem~\ref{thm:deploy} applies to it unchanged; Definition~\ref{def:roa} supplies
  the rest.
\end{proof}

This needs no new data: the members are propagated from one disturbance model and leveled on one
calibration sample. It needs the selection to be blind to the realization. A rule that watched the
error and switched mid-run would be choosing a tube with the data it is being tested on, and the
proposition would not apply. Its whole cost is the factor $M$ in the confidence budget, which moves
the order statistic \eqref{eq:cal} by five ranks, from $r=178$ to $r=173$, at the $N=4000$ and
$\eta=0.05$ used below; Section~\ref{sec:results} reports that cost beside the gain and finds it an
order of magnitude smaller. The rule used below deploys the ellipsoid \eqref{eq:ellmember} wherever
it admits $z_0$ and the union \eqref{eq:union} only where it does not; the first is the sharper
predictor, so the family behaves like it on the bulk of the region and falls back only at the
boundary the second reaches further into.

\subsection{The offline pipeline and what is deployed}\label{ssec:pipeline}

Algorithm~\ref{alg:pipeline} collects the scheme, family and all, and the data divides across it as
Table~\ref{tab:protocol} records.
Fitting and propagating the mixture uses only $\mathcal D_w$, which carries no time order and no
dependence on $K_{\!f}$, and it is done once however many members are built: the two of them read
the same propagated law, one through its first two moments and one through all of it. What is
per-member are the barrier, the level and the table. Calibration of the level is then the only
step of that loop which consumes error trajectories, and it uses them to determine a single scalar;
the exit indicators of \eqref{eq:blockhaz} consume the second sample $\mathcal D_{\rm haz}$, and tabulation of
the two tightenings requires no data. This division renders a gain sweep arithmetic: a candidate
gain re-propagates and re-tabulates in closed form, and only the level is tied to the gain that
produced the trajectories. Two of those steps admit a choice. The level is calibrated once, on the
worst step of the path: applying \eqref{eq:cal} to $h^{(k)}$ separately at each step, at the
per-event level $\alpha/K'$, also meets Definition~\ref{def:prs} and is cheaper, but it is a
different guarantee, and Section~\ref{sec:results} reports it as such. The score that worst
step is taken of is the log density itself rather than its probability transform
\eqref{eq:rankcal}: both are valid, the transform is the one Section~\ref{ssec:pathwise} motivates,
and on these plants it is the looser.

\begin{table}[!t]
  \centering
  \caption{What is fixed before the calibration sample $\mathcal D_{\rm lev}$ is seen, and what is
    not. Only $c_k$ is meant to read it; $m$ is the one quantity selected on a figure computed at
    calibrated levels, and so the one that consumes a multiplicity.}
  \label{tab:protocol}
  {\footnotesize\setlength{\tabcolsep}{4pt}%
  \begin{tabular}{@{}llc@{}}\toprule
    quantity & selected on & sees $\mathcal D_{\rm lev}$\\ \midrule
    $\hat P_w$, $L$ \eqref{eq:wmix} & $\mathcal D_w$, disjoint by Assum.~\ref{ass:data} & \xmark\\
    $\tau$ \eqref{eq:mix} & the propagated $D_k$, no error data & \xmark\\
    $K'$ & covariance settling, hold period & \xmark\\
    $M$ and the budget $\alpha/M$ & fixed in advance, Prop.~\ref{prop:family} & \xmark\\
    $m$ \eqref{eq:mix} & the region, at calibrated levels & \cmark\\
    $c_k$ \eqref{eq:cal} & $\mathcal D_{\rm lev}$, one scalar per member & \cmark\\
    \bottomrule
  \end{tabular}}
\end{table}

\begin{algorithm}[!t]
\caption{Offline: tube formation, calibration and tightening.}
\label{alg:pipeline}
\begin{algorithmic}[1]
\Require disturbance samples $\mathcal D_{w}$ (i.i.d., gain-free); error trajectories
  $\mathcal D_{\rm lev}$ and $\mathcal D_{\rm haz}$ at the deployed $K_{\!f}$; $(A,B)$, $K_{\!f}$,
  $\tau$, $m$, $L_{\mathrm b}$, $\eta$, $\alpha$; the members $d=1,\dots,M$ to build
\Ensure a back-off table $\{\backoff^{(d)}_{j,k}\}$, $\{\backoff^{u\pm,(d)}_k\}$ per member,
  $k=1,\dots,K'$; the selection rule $\sigma$; exit bound
\State fit the disturbance mixture $\hat P_w$ \eqref{eq:wmix} to $\mathcal D_{w}$
  \Comment{$\mathcal D_w$ only}
\State propagate $\hat P_w$ through $\Ak=A+BK_{\!f}$, merging to budget $m$, giving
  $\hat p_{\tau,k}$ \eqref{eq:mix} for $k=1,\dots,K'$ \Comment{Lemma~\ref{lem:prop}; shared}
\For{$d=1,\dots,M$} \Comment{the ellipsoid \eqref{eq:ellmember}, then the union \eqref{eq:union}}
  \State $h^{(k)}\gets$ the member's log density, $k=1,\dots,K'$
  \State $\xi\gets\min_{k\le K'}h^{(k)}(e_k)$ on each trajectory of $\mathcal D_{\rm lev}$
    \Comment{\eqref{eq:jointinv} at $c^{\mathrm r}_k\equiv0$}
  \State $c_k\gets\xi_{(r)}$ by \eqref{eq:cal} at level $\alpha/M$, $k=1,\dots,K'$
    \Comment{one level for the whole path; the budget Prop.~\ref{prop:family} shares}
  \For{$k=1,\dots,K'$} \Comment{closed form, $O(m)$ per entry, no data}
    \State $\backoff^{(d)}_{j,k}\gets$ \eqref{eq:deploy} or \eqref{eq:deployuni}, $j\le J$;\quad
      $\backoff^{u\pm,(d)}_k\gets$ \eqref{eq:deployu} or \eqref{eq:deployuniu}
  \EndFor
\EndFor
\State $\sigma\gets$ the rule of Proposition~\ref{prop:family} \Comment{reads $z_0$, nothing else}
\State $\bar p_{\rm tr},\bar p_{\rm b}\gets$ Clopper--Pearson limits of the exit indicators on
  $\mathcal D_{\rm haz}$; exit bound by \eqref{eq:blockhaz} \Comment{horizons past $K'$}
\end{algorithmic}
\end{algorithm}

The online procedure is Algorithm~\ref{alg:online}, and it is deliberately minimal. The member is
chosen once, before the run, from the nominal initial state, which is what
Proposition~\ref{prop:family} requires and all it requires. The error is not estimated: $z_t$ is a
controller state and is therefore known exactly, so $e_t=x_t-z_t$ is a subtraction and no observer
enters. Neither are the back-offs computed. Each member carries a table of $JK'$ state numbers and
$2K'$ input numbers, indexed by $\kappa(t,i)=\min(t+i,K')$, so no density, no tube and no order
statistic is evaluated while the loop runs; the first solve reads $\kappa=0$ on the input rows,
where $\backoff^{u\pm}_0=0$ since $e(0)=0$. The program solved is \eqref{eq:nmpc}: the same
quadratic program in the same $H$ variables the controller would solve in the absence of a
disturbance, with $J$ numbers subtracted from the state bounds and two from the input box. The cost
divides with the two algorithms: offline the propagation dominates, at $O(K'mL)$ component updates
together with the merge, and is incurred once for the family, each member then adding the $O(m)$
support-function evaluations that fill its $JK'+2K'$ table entries; online there is one table lookup
per facet and horizon step and one quadratic program in $H$ variables, and nothing scales with the
member count, the merge budget, the number of mixture components, or the calibration sample.

The measured $e_t$ enters at one line only, the applied input $u_t=v^\star_{0|t}+K_{\!f}e_t$. It
does not enter the program, and $z_{t+1}$ advances on $v^\star_{0|t}$ rather than on $x_{t+1}$.
This is the indirect-feedback initialization of Section~\ref{ssec:tighten}, under which
feasibility of \eqref{eq:nmpc} is a deterministic property of $z_t$: a realization that puts $e_t$
outside its tube affects coverage, never a solve. A solve may fail only through the tightening, if
$z_t$ leaves the region Definition~\ref{def:roa} names, and the fallback line of
Algorithm~\ref{alg:online} is the whole of the response. The nominal input is dropped and the
feedback term applied alone. The input is applied without saturation, as \eqref{eq:cc} assumes,
so $|u_t|>u_{\max}$ is possible, with the consequence Section~\ref{ssec:controller} states;
Section~\ref{sec:results} reports how often it happens rather than preventing it.

\begin{algorithm}[!t]
\caption{Online: member selection, back-off lookup and the nominal program.}
\label{alg:online}
\begin{algorithmic}[1]
\Require the tables of Algorithm~\ref{alg:pipeline}, one per member, and the rule $\sigma$;
  $(A,B)$, $K_{\!f}$, $Q$, $R$, $P$, $H$, $K'$
\State $z_0\gets$ initial nominal state \Comment{a controller state, not a plant state}
\State $d\gets\sigma(z_0)$ \Comment{once, before the run; $z_0$ and nothing else}
\For{$t=0,1,2,\dots$}
  \State measure $x_t$;\quad $e_t\gets x_t-z_t$ \Comment{exact, since $z_t$ is known}
  \For{$i=1,\dots,H$} \Comment{state rows; table lookup, nothing recomputed}
    \State $\beta_{j,i}\gets\backoff^{(d)}_{j,\min(t+i,K')}$, $j=1,\dots,J$
  \EndFor
  \For{$i=0,\dots,H-1$} \Comment{input rows, at the step the input acts}
    \State $\kappa\gets\min(t+i,K')$;\quad
      $\mathcal U_i\gets[-u_{\max}+\backoff^{u-,(d)}_{\kappa},\ u_{\max}-\backoff^{u+,(d)}_{\kappa}]$
  \EndFor
  \State $v^\star_{0|t}\gets$ solve \eqref{eq:nmpc} from $z_{0|t}=z_t$ with
    $\{\beta_{j,i}\}$, $\{\mathcal U_i\}$ \Comment{$e_t$ does not enter}
  \If{infeasible}
    \State $v^\star_{0|t}\gets0$ \Comment{count in $\nu_{\mathrm{inf}}$; no slack, no re-solve}
  \EndIf
  \State apply $u_t\gets v^\star_{0|t}+K_{\!f}e_t$ \Comment{the one line that uses $e_t$}
  \State $z_{t+1}\gets Az_t+Bv^\star_{0|t}$ \Comment{no re-initialization at $x_t$}
\EndFor
\end{algorithmic}
\end{algorithm}

%% file: sections/06-results.tex
\section{Numerical Results}\label{sec:results}

Two plants are used, and each answers a different question. Example~1
(Section~\ref{ssec:planarres}) reproduces the constraint-tightening benchmark of
\cite{lorenzen2017constraint} entirely, its plant, constraints, prestabilizing gain, risk level and
horizon, so that only the disturbance is ours, a one-sided mixture that makes the asymmetry of
Section~\ref{ssec:supp} present. Being two-dimensional, it is the only place the closed form of
Theorem~\ref{thm:deploy} can be checked against an exact grid, and the only place a published
setting anchors the comparison.

Example~2 (Section~\ref{ssec:setup4}) is a four-dimensional lane-keeping plant, the lateral-error
bicycle model of \cite{rajamani2012vehicle}, driven by four years of measured wind mapped through
the quasi-steady crosswind loading of vehicle aerodynamics: what the tube is asked to cover is a
law nobody selected. Example~3 (Section~\ref{ssec:splitmu}) keeps that plant and that record and
adds a split-$\mu$ road surface, which puts a one-signed moment in the yaw channel and the pose
constraints under load. Each example is then varied one quantity at a time, the gain, the record
and the surface, in Section~\ref{ssec:tab2}, and breadth across the six stations follows in
Section~\ref{ssec:realwind}.

\subsection{Example 1: planar benchmark}\label{ssec:planarres}

\subsubsection{Plant, disturbance and gain}
The plant is the discrete-time second-order system used as the numerical example of
\cite{lorenzen2017constraint}. Its open-loop poles are $0.998\pm0.033j$, so the
uncontrolled error accumulates almost without decay and the prestabilizing gain is essential. No
sampling time is attached to it in the source, so it is used as given.
\begin{equation}\label{eq:planarplant}
  x_{k+1}=\begin{bmatrix}1 & 0.0075\\ -0.143 & 0.996\end{bmatrix}x_k
         +\begin{bmatrix}4.798\\ 0.115\end{bmatrix}u_k+w_k ,
\end{equation}
prestabilized as in that reference by the unconstrained linear-quadratic regulator (LQR) gain for $Q=\mathrm{diag}(1,10)$,
$R=1$, which gives
\begin{equation*}
  K_{\!f}=\begin{bmatrix}-0.2858 & 0.4910\end{bmatrix} ,
\end{equation*}
so $\Ak$ is Schur, with spectral radius $0.64$. Where \cite{lorenzen2017constraint} drives
\eqref{eq:planarplant} with a truncated Gaussian, we replace it by a three-mode disturbance on the
constrained axis, so that the asymmetry the scheme targets is present:
\begin{equation*}
  \begin{aligned}
    w_1&\sim0.65\,\N(-0.054,0.02^2)+0.15\,\N(0.02,0.02^2)\\
    &\quad+0.20\,\N(0.16,0.022^2),
  \end{aligned}
\end{equation*}
with $w_2\sim\N(0,0.02^2)$ and channels standardized by $\vartheta=(0.116,0.040)$. This is
\eqref{eq:wmix} with $L=3$. Iterating Lemma~\ref{lem:prop} from $e(0)=0$ produces the step-$k$ law
\eqref{eq:exactmix}: three components at $k=1$, where $e(1)=w(0)$, nine at $k=2$, and the merge
budget binding from $k=3$ onward. The asymmetry mechanism of Section~\ref{ssec:prop} is
active here, the component means being of unequal magnitude on the two sides of the origin, and the
low-weight far mode at $+0.16$ is one a superlevel set can reach without growing toward it on the
opposite side, which no ellipsoid centered on the mean can do.

The facets $a_j$ and bounds $b_j$ of
\eqref{eq:nmpc-state} and the input bound $u_{\max}$ of \eqref{eq:nmpc-input} are the ones
\cite{lorenzen2017constraint} uses for its feasible-region study,
\begin{equation}\label{eq:planarcon}
  |x_1|\le2,\qquad |x_2|\le3,\qquad |u|\le0.2 ,
\end{equation}
so $J=4$ facets, at that reference's risk level $\eta=0.2$ and over its prediction horizon $H=8$.
The problem posed here is the harder one: the reference imposes \eqref{eq:planarcon} as four
\emph{individual} chance constraints at $0.8$, whereas \eqref{eq:cc} asks for all five events
\emph{jointly}, and its disturbance is a truncated Gaussian, whereas $w_1$ in \eqref{eq:planarplant} is
unbounded and puts a mode at $0.16$ on the constrained axis. Under \eqref{eq:planarcon} the
tightening removes nearly a fifth of the box on the constrained axis and reserves a third of the
steering authority, so no tube can be told from another there; the comparison of Sections~\ref{ssec:cov} and
\ref{ssec:roa1} is therefore run on the tightened variant $|x_1|\le0.6$, $|u|\le0.11$ at the
paper's default $\eta=0.05$, in which the back-off binds.

The remaining settings are shared by both examples: levels calibrated path-wise by
\eqref{eq:jointinv} at $c^{\mathrm r}_k\equiv0$, one level per member for the whole transient
$K'=11$, the larger of the two values Assumption~\ref{ass:data} returns and used on both plants,
at $\alpha/M$ with $\alpha=0.05$ and $M=2$ members, so that the pair carries $1-\alpha$
by Proposition~\ref{prop:family}; $N=4000$ calibration trajectories, $20\,000$ independent
held-out trajectories, the horizon $H=8$ throughout, merge budget $m=10$ by
Section~\ref{ssec:prop}, and the barrier smoothed at
$\tau=0.35$ per coordinate and step, fixed in advance, a six per cent widening of every
marginal. The two sets of Definition~\ref{def:roa} are measured, not
inherited: they are evaluated on a uniform grid, reported as a fraction of it, and read over a run
long enough for the nominal loop to settle ($T=60$ steps on the planar plant, $T=20$ on the
four-dimensional one) which must end inside a target $\Omega$ taken as $2\%$ of the box on each
constrained channel; every comparison across tightenings uses common random numbers. The grids are
$41\times41$ over the planar slice $|x_1|\le0.6$, $|x_2|\le3$, the tightened box used for the
comparison rather than \eqref{eq:planarcon}, and $31\times31$ over the lane-keeping slice
$|e_y|\le0.15$\,m, $|\dot e_y|\le0.6$\,m/s. A region is always drawn on a window wider than its
grid so that its boundary closes, since the state constraint is imposed from the first predicted
step and an initial condition outside the box is admissible whenever the loop can return it inside
in one step; every fraction reported is nonetheless over the grid.
Coverage and violation frequencies below are empirical,
measured on the held-out trajectories; where a margin is thin enough that the Monte-Carlo error
could decide the verdict we give the exact binomial limit on the count as well \cite{clopper1934}.
\subsubsection{Calibration and verification}
Fig.~\ref{fig:tubek} is the object the scheme produces: the sequence $\{\tube_k\}$,
projected on each error coordinate. The program \eqref{eq:nmpc} uses exactly those two envelopes,
their endpoints supplied by \eqref{eq:deploy}, or by \eqref{eq:deployuni} for the union member. The
dotted rule in the figure marks $k=1$ and the dash-dot rule $k=K'$, past which $\kappa(t,i)$ clamps
the index and both envelopes hold flat.
Only one member carries the asymmetry. The mixture
$w_1$ in \eqref{eq:planarplant} is centered, so the propagated mean $\bar g_k$ of \eqref{eq:gaussmean} is zero
and the ellipsoid member is exactly symmetric: it reaches $0.2937$ either way along $e_1$ at $k=1$
and $0.3613$ at $k=11$. The union member is not, because a superlevel set of the max-component
barrier keeps the shape its components make: it reaches $0.2746$ above and $0.1785$ below at $k=1$,
a ratio of $1.54$, and $0.3818$ against $0.3169$ at $k=11$. The asymmetry of
Section~\ref{ssec:supp} is therefore a property of the shape here and not of a displaced mean.

Fig.~\ref{fig:prsw} is the union member's cross-section at $k=1$, the step at which $e(1)=w(0)$ and
the three components of $w_1$ in \eqref{eq:planarplant} appear unreduced. At the calibrated level they overlap
rather than stand apart, so the set is connected: it is distinguished from an ellipsoid by the
asymmetry rather than by a hole. Against the closed form of \eqref{eq:deployuni}, an
$841\times421$ grid scan of the same barrier gives $0.2743$ and $0.3814$ where the support function
predicts the $0.2746$ and $0.3818$ quoted above, agreeing to within one grid cell, and the deployed
pipeline evaluates no grid. Against the true out-of-sample
reach of $e_1$, $0.1752$ and $0.2310$, the deployed ellipsoid member carries $68\%$ and $56\%$
structural excess, the price of covering one joint $n$-dimensional set over a whole path
rather than a marginal quantile per facet. The Gaussian-quantile rule predicts $0.1507$ and
$0.2025$, \emph{below} the true reach at both steps: it takes a normal quantile of moments the far
mode has inflated, and so under-states the reach it is meant to bound.

\subsubsection{Schemes compared}\label{ssec:cmp}
The remainder of this section compares the proposed family against two probabilistic tubes
published for this setting: the moment ellipsoid of \cite{hewing2020recursively}, whose radius
follows from Chebyshev's inequality at the per-step level (the conservative, distribution-free
summary of the same two moments, not the Gaussian-quantile rule used above as a reference for the
reach, which takes a normal quantile from those moments and under-covers where this one
over-covers), and the conformal ellipsoid of \cite{vogel2025conformal}, whose radius is one
quantile of the horizon-maximum whitened score over calibration trajectories. Every scheme is given
the same plant, the same calibration sample, the same held-out sample and the same nominal program
\eqref{eq:nmpc}; only the set and the way it spends that sample differ. The comparison is therefore
between set-based tightenings, which is the class this construction belongs to and the class the
region of Definition~\ref{def:roa} is defined for; what is claimed below is a margin over those,
not a ranking against every distribution-free rule that could be written down.

Table~\ref{tab:gates} names each scheme by its ingredients rather than by a label: $\Sigma_k$
fitted (\emph{fit}) or propagated by Lemma~\ref{lem:prop} (\emph{prop}); the set an ellipsoid
pinned to the origin as both published rules build it (\emph{ell$_0$}),
the ellipsoid \eqref{eq:ellmember} at the propagated mean (\emph{ell}) or the union
\eqref{eq:union} (\emph{uni}); the level by Chebyshev radius ($n/\eta$), by
conformal quantile ($q$) or by equation number; and the input reserve
\eqref{eq:inputback} symmetric (\emph{sym}) or split by side (\emph{spl}). Above the rule are the
two published constructions; below it, the same geometry at the propagated $\Sigma_k$, then the
proposed members and their family.

Two asymmetries survive that equalization. The
first concerns the origin of the second moment: the propagated tube is given the disturbance law and
carries it through \eqref{eq:exactmix}, while the conformal ellipsoid sees that law only through the
trajectories it generates and fits a covariance back from them at each step. Part of any gap between
the two is therefore the source of $\Sigma_k$ and not the geometry or the level rule, so both tables
carry a row with the published geometry and level rule at the propagated $\Sigma_k$; the difference
between that row and the published one is what the propagation is worth by itself. The second is the
kind of statement each makes: Proposition~\ref{prop:cal} is a tolerance region, valid at $1-\eta$
with confidence $1-\alpha$ over the calibration draw, where the conformal quantile is marginally
valid with that draw averaged out and carries no confidence parameter. The published construction is
thus held to the weaker of the two requirements, and every comparison below leans that way. Two
risk conventions are also reported throughout, because a set calibrated for the per-step convention
does not satisfy the joint one: the per-step convention is Definition~\ref{def:prs} at each $k$, and the joint-in-time
convention, which the conformal scheme targets, asks for the whole path at once.

\subsubsection{An admissible run}\label{ssec:adm}
Everything reported below is read off closed-loop runs, and those runs are admissible: the
tightened program is solved at every step, the applied input stays inside its box, and the error
the loop produces is the error the tube was built for. Over $N_{\rm run}=400$ runs from $z_0=0$ under each
scheme that admits an initial state at all, on each of the three examples, no solve was infeasible
and no applied input left its box. The exception is the one the region column reports: where a
tightening empties $\mathcal U_k$ outright (the moment ellipsoid on Examples~1 and~3) every step is
infeasible by construction, so the region is zero and only the set-level measures, which need no
solve, are reported for it. The identity $e_t=x_t-z_t$ underlying \eqref{eq:tube}, which under indirect feedback holds
exactly whenever those two conditions do, is reproduced to $10^{-15}$ on the planar plant and to
$5\times10^{-16}$ on the vehicle plants, so the reach reported below is that of the loop and not of
an open-loop surrogate. Every scheme that admits an initial state meets it.

\subsubsection{Coverage, and what it hides}\label{ssec:cov}
The first column per example in Table~\ref{tab:gates} is Definition~\ref{def:prs} read over the
whole path. Three marks are used throughout both tables: a dagger on a coverage that fell short of
the demanded level before rounding, bold on the best entry of each \emph{exc} and
$\mathcal R$ column among the schemes compared, and a double dagger on a level taken over the half
of the calibration sample that did not carry the covariance, the split the released code applies. The moment ellipsoid returns $1.000$ on all three
examples, since no held-out
path ever leaves it, which is Chebyshev's radius $\sqrt{n/\eta}$ answering a question about tails
with a bound that ignores them. Every other scheme sits between two thousandths below the demanded $0.95$
and fourteen above it, published and proposed alike. Coverage confirms validity; it does not rank.

Where a scheme lands on the wrong side of the level it does so by thousandths, and three
comparator entries do, the deepest the propagated
$\Sigma_k$ at $0.948$ on the measured record. The deficit is not resolvable at this sample size:
on $20\,000$ held-out paths the standard error at $0.95$ is $0.0015$, and the exact binomial tail
of that deepest count under a true $0.95$ is $0.13$. In any case it is what a marginally valid quantile admits rather than a failure
of one, since the conformal statement averages over the calibration draw instead of holding on
each, where Proposition~\ref{prop:cal} holds on a $1-\alpha$ event of it. The proposed family clears the level on all three, and the figures it clears with are
the smaller of its two members' rather than the deployed one's.

One construction is absent from Table~\ref{tab:gates} and belongs here: the per-step tube this
paper carried until now, the same propagated union calibrated by \eqref{eq:cal} at each step. It
does not target the convention the table reads, and against that
convention it returns $0.725$, $0.748$ and $0.798$ where $0.95$ is demanded. Read one step at a time
it is the tightest calibration of any construction here, using $92\%$ of the risk budget at the
worst step of the tightening on the planar plant where the others spend $11$--$19\%$; read over a
maneuver it fails, because a tube calibrated per step says nothing about the path. Every column of
Table~\ref{tab:gates} uses the joint convention.
Where a per-step calibration is named below it is this comparison row, at the per-event level
$\alpha/K'$ of Section~\ref{ssec:cover}; it is not a setting of the deployed rule.

\subsubsection{Predicted reach against the true one}\label{ssec:excess}
Definition~\ref{def:prs} is one-sided: it is met by any set large enough, so a tube that covers
because it is right cannot be told from one that covers because it is loose. The two are told apart
by the distance between the reach a tube predicts and the reach the error law possesses. Fix a
direction $a$ and a step $k$: the \emph{predicted reach} is the support function
$\backoff_k(a)=\max\{a^\top e:e\in\tube_k\}$, and the \emph{true reach} at the same level is the
smallest bound the law of $e_k$ itself respects there,
\begin{equation}\label{eq:reach}
  \rho_k(a)=\inf\{r\in\R:\ \Prob{a^\top e_k\le r}\ge1-\eta\} .
\end{equation}
The ratio $\backoff_k(a)/\rho_k(a)$ is the \emph{excess} the tightening carries in $a$, bounded
below by one for a tube meeting Definition~\ref{def:prs} there. Reported here is one figure per
constrained \emph{coordinate} rather than per facet, so the reference it divides by is the
symmetric envelope
$\rho^{\mathrm s}_k(a)=\inf\{r:\Prob{|a^\top e_k|\le r}\ge1-\eta\}$, which dominates both
$\rho_k(a)$ and $\rho_k(-a)$: the reported figure is the larger predicted reach divided by that
envelope, so it is no larger than the largest facet-wise ratio, equally for every scheme compared.
The excess is not a quantity a controller can be given, since $\rho_k$ presumes the law, but it is
one these examples can measure, because the law is available: the exact pushforward
\eqref{eq:exactmix} carries no reduction, so held-out disturbance trajectories drawn from
\eqref{eq:wmix} and pushed through \eqref{eq:tube} sample $e_k$ itself and the order statistic of
$|a^\top e_k|$ estimates $\rho^{\mathrm s}_k$. The budget $m$ of \eqref{eq:mix} enters the tube and
never the reference, so the excess accounts for the reduction of each tightening as well as for its
level and its shape. At $k=K'$ the two
constrained coordinates reach $e_1=0.2310$ and $e_2=0.0779$ on the planar plant, and
$(e_y,e_\psi)$ reaches $(0.0200,0.0033)$ and $(0.0214,0.0065)$ on Examples~2 and 3. The second
column per example reports the ratio, averaged over those two coordinates, and it separates what
coverage did not. The moment ellipsoid predicts $3.2$ to $5.0$ times the reach the error has: it
satisfies Definition~\ref{def:prs} perfectly by being three to five times too large, which is
exactly what a one-sided measure is unable to report.

Between the published construction and the proposed family the two four-dimensional examples
separate what the planar one does not: reductions of $10.8$ and $7.4$ per cent down their
\emph{exc} columns of Table~\ref{tab:gates}, against a wash on the planar plant, where the family
concedes half of one per cent. The propagation of Lemma~\ref{lem:prop} carries part of that, and the first
row below the rule isolates the factor on a geometry that is not ours: given the propagated
$\Sigma_k$ in place of its estimate, with the data, the level rule and the shape unaltered, the
published ellipsoid improves on every example. That is the evidence for the position taken in
Section~\ref{ssec:prop}: with the disturbance law given, carrying it through the dynamics predicts
the error better than fitting it back from the trajectories that law generates. The rest of the
margin is the level rule \eqref{eq:jointinv} and the mean the propagation supplies, which the
ellipsoid member adds on top; on the planar plant they give back what the propagation saved and
a hundredth beyond it; on the vehicle plants they do not.

The two members are not equally sharp, and the table reports the ellipsoid member's excess for the
family. A superlevel set which encloses a low-weight far mode rather than intersecting it reaches
further in the directions that mode occupies, and the excess, being an average over the constrained
coordinates, reflects that. The ellipsoid member is also the one deployed on all but $8.1$, $0$ and
$0.4$ per cent of the region; the contribution of the union is to the region, and
Section~\ref{ssec:roa1} quantifies it.

The level rule deployed is the plainest of the three: a single common level on the log density,
\eqref{eq:jointinv} at $c^{\mathrm r}_k\equiv0$. The three rules are compared with each member
leveled alone at the full budget $\alpha$, which is why the figures here sit a hundredth below
the table's, whose rows carry the $\alpha/M$ the family shares. On the union member it predicts
$1.61$, $2.16$ and
$2.07$, against $1.66$, $2.32$ and $2.19$ for the probability transform \eqref{eq:rankcal} evaluated
under the propagated density, and $1.67$, $2.51$ and $2.45$ for the same transform estimated from a
split of the calibration sample, a rank at resolution $2/N$ which degrades as the law it must rank
acquires components. The ordering is the same on the ellipsoid member, $1.57$, $1.80$ and $1.89$
against $1.59$, $1.94$ and $2.00$, so the transform loses all six comparisons. Putting the per-step scores on a common probability scale is what allows one
threshold to be used at all; on these plants the density scale it starts from is already the better
of the two, and the transform is reported rather than deployed. On the planar plant the per-step
tube of Section~\ref{ssec:cov} is sharper than any row of the table, at $1.35$, while on the two
vehicle plants it goes the other way, $2.04$ and $2.03$ against the table's $1.81$ and $1.89$; and
it is the construction that misses the level on all three. Accuracy and validity are separate
properties, and are reported in separate columns.

\subsubsection{Region of attraction}\label{ssec:roa1}
\begin{figure}[!t]
  \centering
  \includegraphics[width=0.80\columnwidth]{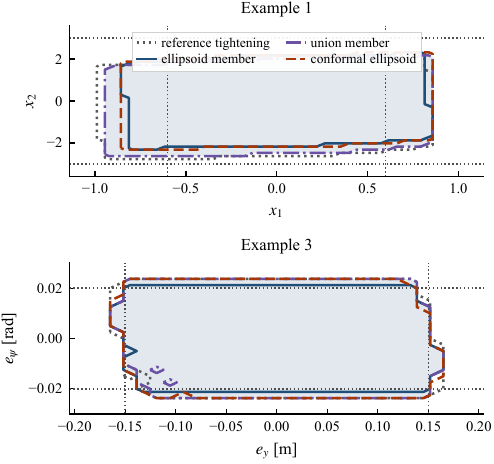}
  \caption{Region of attraction of Definition~\ref{def:roa}, as initial states $x(0)$ on Example~1
    (top) and, in the constrained pose plane, Example~3 (bottom): the conformal ellipsoid, the two
    members with the family shaded, and the reference tightening of Section~\ref{ssec:roa1}, which
    no scheme can construct. The window is wider than the constraint box, dotted. The tables score
    Example~3 on the $(e_y,\dot e_y)$ slice of Section~\ref{ssec:planarres}; the panel is drawn on
    the $(e_y,e_\psi)$ plane instead, where the region closes, so its shape is not the one the
    $\mathcal R$ column measures.\label{fig:roacmp}}
\end{figure}

The third column per example is Definition~\ref{def:roa}, thinned by the closed-loop check of
Section~\ref{ssec:tighten}: initial states from which the tightened
program stays feasible for the whole run, the loop is driven into the target neighborhood, and the
realized path-wise violation of the original constraint stays inside $\eta$. Fig.~\ref{fig:roacmp}
draws them, together with the reference tightening below, as sets of initial conditions of the true
state $x(0)$, which under indirect feedback is $z(0)$ since $e(0)=0$. One row is settled by this
column and no other. The moment ellipsoid admits no initial state at all
on the planar plant or on the split-$\mu$ surface: the reserve \eqref{eq:inputback} its size demands
exceeds the steering authority, so $\mathcal U_k$ is empty and \eqref{eq:nmpc} is infeasible before
any initial state is tried. It survives on the measured record alone, and only because that record
is the mildest disturbance in the study. That is the failure the excess column predicted from a
coverage of $1.000$, and the reason for reporting the excess at all.

Between the published construction and the proposed family the ordering of
Section~\ref{ssec:excess} holds on this column too: a gain of $6.7\%$ on the planar plant at a
coverage that is higher rather than lower, eight thousandths on the split-$\mu$ surface, and nothing
at all on the measured record, where both reach the same figure exactly because the pose box is
wide relative to the error and what bounds the region is the plant and the window rather than the
tightening. The region is also the measure on which the union contributes, and it does so as a
second member rather than as a sharper set: on the planar plant the two members are not nested, so
Proposition~\ref{prop:family} lets the controller take both, which certifies more than either and
more than the $0.728$ the union reaches alone at the full budget $\alpha$. Sharing the budget
reduces the region by two parts in a thousand against the sixty-one the union contributes.

What the disturbance permits sets the scale of the column. Take the true
marginal reach the error law has in each facet direction at each step, read off the same held-out
sample, and scale that whole profile by the one factor that brings the joint violation to exactly
$\eta$: no tightening meeting \eqref{eq:cc} can be uniformly smaller, and no scheme knows
it. That reference admits $0.757$ of the grid on the planar plant and $0.944$ on the split-$\mu$
surface, of which the family reaches $99.5$ and $99.8$ per cent where the published construction
reaches $93.3$ and $98.9$. The comparison
is against a tightening no scheme can construct, not against a proven supremum: minimality in
every direction at once is what the scaling delivers, and a valid tightening that allocated risk
unevenly across facets and steps is not excluded from admitting a state this one refuses. On the
plant where the constraints are active the family therefore very nearly exhausts the region this
reference admits.

One further check is obtained with that reference. On Examples~1 and~3 the reference tightening,
both members and the published construction admit no initial state that the Monte-Carlo test then
rejects, so their regions are what they claim. The per-step tube is the exception, and it shows
what the column cannot see on its own. On the planar plant it admits
$0.867$ and certifies $0.344$: a tube that holds the path only $0.725$ of the time cannot certify
what it admits. On the vehicle plants it certifies $0.942$ like everything else, while still holding
the path only $0.75$ to $0.80$ of the time. The region test misses that failure and the coverage
measure catches it, which is why the two are reported apart.

\begin{table*}[!t]
  \centering
  \caption{Three measures on the three examples: \emph{cover}, the held-out probability that the
    whole error path stays inside the tube; \emph{exc}, the larger predicted reach over the true
    symmetric envelope $\rho^{\mathrm s}_k$ of Section~\ref{ssec:excess};
    and $\mathcal R$, the certified region as a fraction of the grid of
    Section~\ref{ssec:planarres}. Marks are read in
    Section~\ref{ssec:cov}.}
  \label{tab:gates}
  {\footnotesize\setlength{\tabcolsep}{3.0pt}%
  \begin{tabular}{@{}lcclc rrr rrr rrr@{}}\toprule
    & \multicolumn{4}{c}{ingredients}
    & \multicolumn{3}{c}{Ex.~1: planar}
    & \multicolumn{3}{c}{Ex.~2: Gangneung}
    & \multicolumn{3}{c@{}}{Ex.~3: $+$ split-$\mu$}\\
    \cmidrule(lr){2-5}\cmidrule(lr){6-8}\cmidrule(lr){9-11}\cmidrule(l){12-14}
    scheme & $\Sigma_k$ & set & level & resv
           & cover\,($0.95$) & exc\,$\downarrow$ & $\mathcal R\,\uparrow$
           & cover\,($0.95$) & exc\,$\downarrow$ & $\mathcal R\,\uparrow$
           & cover\,($0.95$) & exc\,$\downarrow$ & $\mathcal R\,\uparrow$\\ \midrule
    moment ellipsoid \cite{hewing2020recursively} & fit & ell$_0$ & $n/\eta$ & sym & $1.000$ & $3.22$ & $0.000$ & $1.000$ & $4.96$ & $0.889$ & $1.000$ & $4.83$ & $0.000$ \\
    conformal ellipsoid \cite{vogel2025conformal} & fit & ell$_0$ & $q^{\ddagger}$ & sym & $0.952$ & $1.57$ & $0.706$ & $0.953$ & $2.03$ & $\mathbf{0.942}$ & $0.950^{\dagger}$ & $2.04$ & $0.934$ \\
    \midrule
    conformal, $\Sigma_k$ propagated & prop & ell$_0$ & $q^{\ddagger}$ & sym & $0.949^{\dagger}$ & $\mathbf{1.54}$ & $0.716$ & $0.948^{\dagger}$ & $1.91$ & $\mathbf{0.942}$ & $0.950$ & $1.98$ & $\mathbf{0.942}$ \\
    ellipsoid member & prop & ell & \eqref{eq:jointinv} & spl & $0.964$ & $1.58$ & $0.692$ & $0.953$ & $\mathbf{1.81}$ & $\mathbf{0.942}$ & $0.957$ & $\mathbf{1.89}$ & $0.938$ \\
    union member & prop & uni & \eqref{eq:jointinv} & spl & $0.964$ & $1.62$ & $0.726$ & $0.958$ & $2.17$ & $\mathbf{0.942}$ & $0.957$ & $2.08$ & $0.941$ \\
    \textbf{proposed}: the two members & prop & both & \eqref{eq:jointinv} & spl & $0.964$ & $1.58$ & $\mathbf{0.753}$ & $0.953$ & $\mathbf{1.81}$ & $\mathbf{0.942}$ & $0.957$ & $\mathbf{1.89}$ & $\mathbf{0.942}$ \\
    \bottomrule
  \end{tabular}}
\end{table*}

\subsubsection{Scope of the geometric advantage}\label{ssec:geom}
The effect of the union on the tightening is visible facet by facet, and is concealed by the
average excess. At
$k=K'$ the union member's support on $e_1$ is $0.3818$ against the ellipsoid member's $0.3613$,
$5.7\%$ further, and on $e_2$ it is $0.1229$ against $0.1237$, slightly less. A superlevel set of
the max-component barrier does not shrink a total; it divides it differently between opposing
facets, growing in the
directions the far mode occupies and giving that back on the others. On this plant the trade is
favorable where it counts, the region rising while the excess, being an average over the two
coordinates, records only the growth. On the split-$\mu$ plant of
Section~\ref{ssec:splitmu} the same redistribution acts in the opposite direction, since there the far mode
lies along the facet under load. Two limits follow. A favorable division needs the far mode to lie
away from the binding facet, which is a property of the plant rather than of the construction, and
it needs the transient: propagation through a Schur $\Ak$ drives the settled law toward a Gaussian
for which a covariance ellipsoid is already near-optimal.

\Figure[!t](topskip=0pt, botskip=0pt, midskip=0pt)[width=0.86\columnwidth]{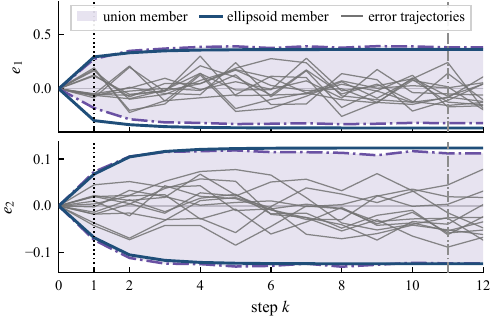}
{Example~1: projections of the two tube members onto the constrained error coordinates, together
 with twelve error trajectories. The ellipsoid member is symmetric, whereas the union member is
 asymmetric.\label{fig:tubek}}
\Figure[!t](topskip=0pt, botskip=0pt, midskip=0pt)[width=0.88\columnwidth]{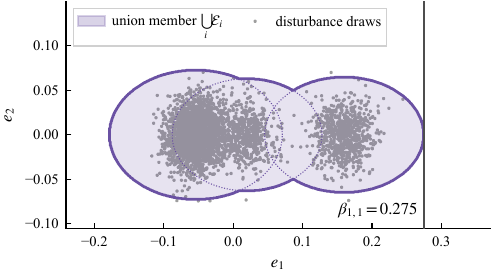}
{The \emph{union member} of Example~1 at $k=1$, the one step at which no reduction applies, so that
 $e(1)=w(0)$ and the three components of $w_1$ in \eqref{eq:planarplant} appear unreduced; the
 ellipsoid member is not drawn. Dots are disturbance draws at that step and the dotted curves are
 the three components the set is the union of.\label{fig:prsw}}

\subsection{Example 2: lane keeping under measured wind}\label{ssec:setup4}

\subsubsection{Plant, constraints and gain}

The plant is the lateral-error bicycle model of a midsize sedan \cite{rajamani2012vehicle} with
state $x=[e_y,\dot e_y,e_\psi,\dot e_\psi]^\top$ and front steering input $u=\delta_f$. Writing
$C_\Sigma=2(C_f{+}C_r)$, $C_\Delta=2(C_fl_f{-}C_rl_r)$ and
$C_{\rm II}=2(C_fl_f^2{+}C_rl_r^2)$, the continuous-time model is
\begin{equation}\label{eq:bike}
  \dot x=
  \begin{bmatrix}
    0 & 1 & 0 & 0\\[1pt]
    0 & -\dfrac{C_\Sigma}{m_vV_x} & \dfrac{C_\Sigma}{m_v} & -\dfrac{C_\Delta}{m_vV_x}\\[4pt]
    0 & 0 & 0 & 1\\[1pt]
    0 & -\dfrac{C_\Delta}{I_zV_x} & \dfrac{C_\Delta}{I_z} & -\dfrac{C_{\rm II}}{I_zV_x}
  \end{bmatrix}x
  +\begin{bmatrix}0\\[1pt]\dfrac{2C_f}{m_v}\\[4pt]0\\[1pt]\dfrac{2C_fl_f}{I_z}\end{bmatrix}u ,
\end{equation}
with $m_v=1573$\,kg, $I_z=2873$\,kg\,m$^2$, $l_f=1.10$\,m, $l_r=1.58$\,m,
$C_f=C_r=8\times10^4$\,N/rad and $V_x=20$\,m/s, exactly discretized at $T_s=0.1$\,s to the pair
$(A,B)$ of \eqref{eq:sys} and prestabilized by the LQR gain for
$Q=\mathrm{diag}(10,1,5,1)$, $R=50$. Every entry of \eqref{eq:bike} that carries $V_x$ does so in
a denominator, so the plant (and with it $\Ak$, the tube and both tightenings) is a function of
the operating speed. Everything below is at the design speed, where $\Ak$ has spectral radius $0.72$.

The pose-error box is $|e_y|\le0.15$\,m and $|e_\psi|\le0.020$\,rad, giving $J=4$ facets. The
steering bound is fixed by the lane-keeping standards rather than by the actuator. ISO~11270
\cite{iso11270} caps the lateral acceleration such a system may command at $3$\,m/s$^2$. In the
steady turn of \eqref{eq:bike} that acceleration is reached at $8.46\times10^{-3}a_y$ rad of
road-wheel angle at $V_x=20$\,m/s, so $u_{\max}=0.025$\,rad.
Four states are needed to carry a gust. A side force acting at a center of pressure ahead of the
center of gravity delivers a yaw moment as well as a lateral acceleration, which two states cannot
carry, and that channel supplies a tenth of the input tightening.
A lateral gust reaches the state through a fixed channel, and it is drawn once per $1$\,s cycle and
held rather than redrawn at every sample, so that what the plant meets has the duration a gust has.
Both are modeling choices rather than measurements, and Appendix~\ref{app:chan} states them
and what they leave for this section: an augmented state carrying the held gust, and nothing in
Section~\ref{sec:tube} changed by it. Only the law of the gust separates the two examples that use
this plant.

Definition~\ref{def:prs} holds on this plant and fails over the path as it did on the planar one.
Over $20\,000$ held-out samples the per-step tube of \eqref{eq:cal} carries
$\Prob{e_k\in\tube_k}=0.9527$ at its worst step against the demanded $0.95$, spending $95\%$ of the
risk budget there, yet retains the whole error trajectory only $0.748$ of the time, a realized exit
of $0.252$ against a demanded $\eta=0.05$. That is what the path-wise calibration of
Section~\ref{ssec:pathwise} repairs.

Past $K'$ the picture divides by plant, and the division is the hypothesis of
Proposition~\ref{prop:blockhaz} rather than its conclusion. On the planar plant, where a fresh
disturbance enters at every step and the error law does settle, the bound holds and is not vacuous:
over $20\,000$ trajectories run to $K=60$ the transient exit rate gives $\bar p_{\rm tr}=0.039$ and the
designated settled block $\bar p_{\rm b}=0.022$ per $L_{\mathrm b}=5$ steps ($0.0044$ per step against the design
level $\eta/L_{\mathrm b}=0.01$), so \eqref{eq:blockhaz} returns $0.258$ at $K=60$ against a
realized exit of $0.200$.

On the lane-keeping plant the gust is held for ten steps by \eqref{eq:zoh}, and the settled error law is
therefore \emph{periodic} rather than stationary: measured step by step past $K'$, the exit rate of
the $K'$ tube cycles with the hold, peaking at $0.27$ one step after each refresh and falling by an
order of magnitude in between.
Proposition~\ref{prop:blockhaz} asks for stationarity in the settled regime and does not have it
here, and \eqref{eq:blockhaz} is correspondingly vacuous, returning $3.68$ at $K=60$. Nor is the
remedy to align the tightening to the phase of the cycle, since the law one step after the refresh at
$k=12$ is not the law one step after the refresh at $k=2$: it carries eleven steps of accumulated
disturbance, and reusing the transient entry raises the exit rate to $0.50$. On a held disturbance the tube certifies the
transient, $k\le K'$, which is what
Definition~\ref{def:prs} and every column of Tables~\ref{tab:gates} and~\ref{tab:vary} report.
Certifying beyond it would require $K'$ to be carried past one full hold period so that the
tightening can cycle over settled entries, which is a different indexing from
$\kappa(t,i)=\min(t+i,K')$ and is not claimed here.

\subsubsection{The gust law, from measured wind}\label{ssec:wind}
Nothing above fixes the gust law, and it is not assumed here: it is fitted to measured wind, so
that the only modeling choice left in the example is the channel the physics already determines.
The records are hourly wind speed, gust and direction at six Korean cities over 2021--2024,
$35\,064$ hours each \cite{openmeteo,era5}. The plant requires a lateral acceleration rather than a
wind speed, and the two are connected by the quasi-steady crosswind loading standard in
vehicle aerodynamics \cite{hucho1998aero,baker1991crosswind,brandt2022crosswind}, stated in
Appendix~\ref{app:aero}: the wind relative to a vehicle carrying its own forward speed acts as a
side force through a yaw-angle-dependent coefficient, and that force divided by the mass is the
gust acceleration $a_{y,k}$ the channel receives. There is no gust multiplier anywhere in the
chain, since the record enters through the bare physical side force, and the coefficient is
saturated past its linear range.

Of the six records the study uses Gangneung, whose $a_y$ deviation at $V_x=20$\,m/s is $0.209$\,m/s$^2$
against $0.194$--$0.302$ over the six, and which carries the strongest skew of any of them,
$-0.60$. Fitting a Gaussian mixture to the record at the order cap of
Section~\ref{ssec:realwind} gives four components,
\begin{equation}\label{eq:aymix}
  \begin{aligned}
    \hat P_g=\ &0.414\,\N(-0.094,0.072^2)+0.277\,\N(0.098,0.084^2)\\
    +\ &0.209\,\N(0.238,0.119^2)+0.100\,\N(-0.378,0.207^2),
  \end{aligned}
\end{equation}
centered as the propagated recursion requires. It is multimodal, and its far mode is the light one.
The record is a library of magnitudes rather than a time series: hourly observations cannot resolve
the duration of a gust, so $N_h$ is set by \eqref{eq:zoh} and the draws are i.i.d.\ across cycles,
as Assumption~\ref{ass:data} requires.

\paragraph{What the measured record decides}
The Example~2 columns of Table~\ref{tab:gates} carry the comparison on a disturbance nobody chose.
What the margin here is smaller for is that a wind record is not one-signed in the way a surface
is: the record is skewed, and the propagation damps that only slightly
(Section~\ref{ssec:realwind}). The region of attraction separates only the moment ellipsoid, and
only partly, because the pose box is wide relative to the error on this record and there is room
to be wrong in. Every sharp scheme reaches the same figure, so what bounds the region here is the
plant and the window rather than the tightening; it takes a surface to make that column
say anything, which is what Example~3 supplies. One choice inside the construction does move, and
Section~\ref{ssec:excess} reports it across all three examples: the level rule. Four mixture
components suffice for a rank estimated from the calibration sample to degrade visibly, which is
the regime Section~\ref{ssec:pathwise} says the model transform exists for; that neither transform
pays here is the finding, not the premise.
\subsection{Example 3: the same lane on a split-$\mu$ surface}\label{ssec:splitmu}
Example~2 leaves the asymmetry out of the disturbance and, with it, the property the tube's geometry
exists to exploit. A road can put it back, and physically rather than by assumption: a surface of
unequal friction under the two sides of the vehicle delivers a one-signed yaw moment, derived in
Appendix~\ref{app:mu}. At the contrast used here ($\mu_{\rm hi}=0.9$ against $\mu_{\rm lo}=0.4$ at
half the available effort) it is $\ddot\psi_\mu=0.520$\,rad/s$^2$, carried on a fraction
$p_\mu=0.10$ of the held intervals. The
disturbance the propagation sees is therefore the product of the wind law \eqref{eq:aymix} with that
two-state surface, eight components against four. Because that channel is one-signed the propagated
mean is displaced, unlike on the planar plant, so here the ellipsoid member is asymmetric as well,
$1.13$ on the yaw facet and $1.15$ on the input reserve.

\begin{figure}[!t]
  \centering
  \includegraphics[width=0.88\columnwidth]{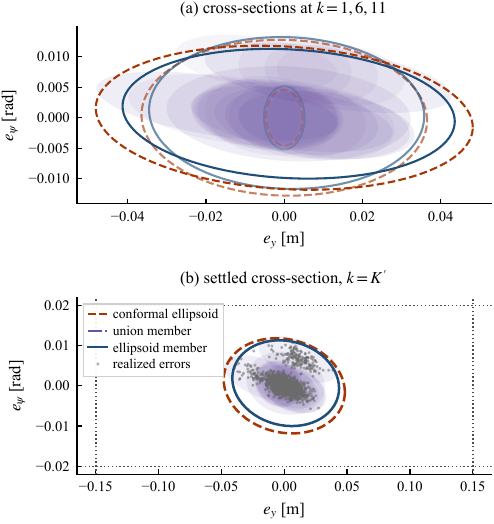}
  \caption{Example~3: tube cross-sections in the plane of the two constrained pose coordinates at
    $k=1$, $6$ and the settled step $K'=11$, later steps in stronger shades and the union member
    filled. The two proposed members are compared with the conformal ellipsoid, and panel~(b)
    repeats the settled step against held-out errors and the pose
    box.\label{fig:tubespace}}
\end{figure}

Nothing about the wind changes: it is the measured record of Example~2, at the same magnitude and
the same shape, so this rung adds the surface and only the surface, and the one-sidedness the tube
is built for is a property of the road rather than an
assumption about the wind. It is also low-weight and confined to one channel, the configuration a
single ellipsoid handles worst. Fig.~\ref{fig:tubespace} shows what that produces: the three
constructions drawn in the plane of the two constrained pose coordinates, at two steps of the
transient and at the settled step, on the same axes and at the same demanded level.
The surface channel settles at a deviation of $0.157$\,rad/s$^2$ and carries the pose yaw deviation
from $0.0016$ to $0.0026$\,rad, leaving the stationary pose at $(0.010,\allowbreak
0.012,\allowbreak 0.003,\allowbreak 0.008)$. The yaw box $|e_\psi|\le0.020$ is the one that now has
work to do.

\subsubsection{What the surface decides}
The surface nearly doubles the settled yaw reach, from $0.0033$ to $0.0065$\,rad, and the schemes
separate on how they absorb it. The moment ellipsoid predicts $0.0283$\,rad in that channel against
a true $0.0065$, and the region it held on the same record without the surface falls to nothing:
the reserve its size demands exceeds the steering authority, so $\mathcal U_k$ empties before any
initial state is tried. The published ellipsoid
holds its region, because at this friction contrast the pose box is still wide relative to the
error; what happens when the contrast is widened is the subject of Section~\ref{ssec:tab2}, where
that construction also admits nothing. The propagation again reduces the excess, by $2.9\%$. Across the three
examples it has now improved the prediction by $1.9$, $5.9$ and $2.9$ per cent, on a measured law
and on a measured law with a second channel added, and Table~\ref{tab:vary} carries it to nine
settings with no exception (once by less than the table's rounding). That is the result the paper
rests on.

The union superlevel set is the ingredient this example was meant to vindicate on the excess, and it
does not. It predicts a greater reach than the ellipsoid member on the wider facet of \emph{both}
constrained channels,
$0.0480$ against $0.0436$\,m laterally and $0.0123$ against $0.0113$\,rad in yaw, so the average
excess increases, from $1.89$ to $2.08$. A superlevel set of the max-component barrier encloses a
low-weight far mode rather than cutting through it, and here that mode lies along the binding
facet: a yaw moment is what a split-$\mu$ surface delivers and the yaw box is what it loads, so
growth toward that mode is penalized in the channel under load and yields no benefit elsewhere.
This is the first limit of Section~\ref{ssec:geom}, met by a physical plant, and what the union is
worth here is not sharpness but a second region. Two claims nonetheless survive, the first over all
nine settings of Tables~\ref{tab:gates} and~\ref{tab:vary} and the second over the three of
Table~\ref{tab:gates}, which is where the moment ellipsoid appears; they are what
Section~\ref{sec:conclusion} carries. Propagating the disturbance law through the dynamics predicts
the error better than estimating it
from the error, on every law tried. A set that satisfies Definition~\ref{def:prs} perfectly can
over-predict the reach three- to fivefold and be infeasible everywhere, which no coverage figure
reveals and the excess of \eqref{eq:reach} reports directly.

\subsubsection{Sensitivity of the comparison}\label{ssec:sens}
\emph{Calibration budget.} Each budget below is swept alone, on Example~2's plant and record,
with the level rule at the values above. The two constructions spend a sample differently: the
ellipsoid member devotes all of it to one scalar, since its shape is propagated, whereas the
published ellipsoid must spend half of it on a covariance at each step and the other half
on a radius. Over five draws at each budget
the member's settled back-off on $e_y$ falls from $0.0427$ to $0.0356$\,m as $N$ grows from $100$
to $4000$, and its draw-to-draw spread from $\pm0.0046$ to $\pm0.0003$. Its path coverage
approaches the level from above throughout, $0.986$ at $N=100$ and $0.952$ at $N=4000$: that is the
conservatism of the binomial rank at $\alpha/M$. The published ellipsoid, which estimates its
whitening on the half of the sample it does not rank
{\cite[eqs.~(14)--(15)]{vogel2025conformal}}, spends the budget the other way. Its back-off falls
from $0.0498$ to $0.0396$\,m over the same range and its spread only from $\pm0.0052$ to
$\pm0.0011$, nearly four times the member's at $N=4000$; and its path coverage crosses the level from
above rather than settling on it, $0.983$ at $N=100$ and $0.947$ at $N=4000$. Neither observation
contradicts a guarantee: the conformal statement is marginal over the draw, and
Proposition~\ref{prop:cal} asks only that the level sample be disjoint from the fit.

\emph{Prediction horizon.} Definition~\ref{def:roa} is read at one $H$, so the column could be a
property of that horizon. On the planar plant it is not: at $H=6$, $8$ and $10$ every scheme of
Table~\ref{tab:gates} certifies the same fraction of the grid to three places, so the ordering and
the margin are properties of the tightening. What bounds the region is the input reserve,
which no horizon lengthens.

\emph{Merge budget.} The budget cannot reach the ellipsoid member, and the sweep confirms the
algebra: its region is $0.692$ at $m=2,5,10,50$ and $250$ alike, because moment-matched reduction
leaves $\bar\Sigma_k$ where it found it. The union member does see $m$, and not monotonically. On
the lane-keeping plant the room left between the opposing $e_y$ facets is $0.2341$, $0.2295$,
$0.2226$ and $0.2230$\,m at $m=2,5,10$ and $250$, so the facet prefers the coarse end; on the planar
plant the region prefers a different coarse value, $0.723$, $0.715$, $0.726$, $0.690$ and $0.673$ at
$m=2,5,10,50$ and $250$, and the family with it, $0.750$, $0.754$, $0.753$, $0.736$ and $0.722$. The
two criteria therefore agree on the range and not on the point (the union member peaks at $m=10$
and the family at $m=5$), and $m$ is fixed at $10$
rather than optimized: within $\{2,5,10\}$ the family's region differs by half a per cent and the
union member's by one and a half, where by $m=250$ the finer mixture has cost the two of them
$4.1$ and $7.3$ per cent. The direction is the one Section~\ref{ssec:prop}
predicts. A coarse merge absorbs the spread of the means it discards into the covariances it keeps,
so the barrier it leaves is fatter in the tails and flatter in the modes, and the order statistic
settles lower on it. A fine merge resolves every mode and the level must climb to cover the
thinnest. Neither budget is the more faithful approximation, and fidelity is not
what decides the region. Coverage is flat at $0.953$--$0.958$ across the whole
sweep, as Proposition~\ref{prop:cal} requires of any budget, so no part of the guarantee is
consumed by the choice.

\subsection{Robustness of the comparison}\label{ssec:tab2}

Table~\ref{tab:gates} fixes a controller, a wind record and a road surface, and each is a choice.
Table~\ref{tab:vary} varies one at a time over the three schemes the comparison is between: the
published construction, the same construction with the estimation asymmetry removed, and the
proposed family. The gain is redesigned twice on the planar plant, once by weighting the input a
hundred times more heavily ($\|K_{\!f}\|$ falls from $0.568$ to $0.254$) and once by
flattening the state weighting, which leaves $\|K_{\!f}\|$ at $0.302$ but slows the closed-loop
decay, the spectral radius of $\Ak$ rising from $0.64$ to $0.87$; the record is replaced by two of the other stations; and the
surface is made worse twice, by widening the contrast $\mu_{\rm hi}-\mu_{\rm lo}$ of
Appendix~\ref{app:mu} at the same utilization $\lambda_b$.

One reading holds in every one of the six settings: the proposed family predicts the settled reach
more accurately in all six, by $0.6$--$14\%$, independently of the controller, the record or the
surface. Coverage does not support a reading of the same strength, and is not given one.
The family clears the demanded level in all six where the published construction is marked short
in four; at the sample size of Section~\ref{ssec:cov} only Jeju's $0.9444$
is distinguishable from the level, at an exact binomial tail of $0.0002$, where Seoul's $0.9486$ is
not, at $0.19$. The propagated $\Sigma_k$ does
not repair it, missing at $0.9467$ on the same record: the level rule is what falls short there,
and it is the marginal one. Since the comparator now reproduces the released construction, split
included, that reading is no longer confounded by an implementation of ours.

The region admits a statement which the first table could not support. On the planar plant, where the constraints
bind, the family gains $13.1\%$ and $11.0\%$ over the published construction under the two
redesigned gains, more than the $6.7\%$ of Table~\ref{tab:gates}, and by the same mechanism: the
two members admit different initial states and Proposition~\ref{prop:family} takes both, on
$11.9\%$ and $10.1\%$ of the certified region respectively. On the measured records every scheme
saturates at $0.942$, which is the window rather than the tightening. On the harsher of the two
surfaces the published construction admits nothing at all, its reserve emptying $\mathcal U_k$
somewhere in the run, where the same geometry carrying the propagated $\Sigma_k$ certifies $0.891$
and the family $0.872$: past that severity the comparison is no longer between two regions but
between having one and not.

\begin{table}[!t]
  \centering
  \caption{One variation at a time, against the setting of Table~\ref{tab:gates}. Measures and
    marks are as there, with coverage to four places so that a dagger and the figure beside it
    agree. The middle scheme is the published one carrying the propagated $\Sigma_k$.}
  \label{tab:vary}
  {\footnotesize\setlength{\tabcolsep}{4pt}%
  \begin{tabular}{@{}lrrr@{}}\toprule
    setting and scheme & cover\,($0.95$) & exc\,$\downarrow$ & $\mathcal R\,\uparrow$\\ \midrule
    \addlinespace[1pt]
    \multicolumn{4}{@{}l@{}}{\emph{Ex1, soft $R$}} \\
    \quad conformal ellipsoid \cite{vogel2025conformal} & $0.9552$ & $1.59$ & $0.739$ \\
    \quad the same, $\Sigma_k$ propagated & $0.9546$ & $1.59$ & $0.738$ \\
    \quad \textbf{proposed}: the two members & $0.9585$ & $\mathbf{1.58}$ & $\mathbf{0.836}$ \\
    \addlinespace[1pt]
    \multicolumn{4}{@{}l@{}}{\emph{Ex1, flat $Q$}} \\
    \quad conformal ellipsoid \cite{vogel2025conformal} & $0.9565$ & $1.54$ & $0.693$ \\
    \quad the same, $\Sigma_k$ propagated & $0.9527$ & $\mathbf{1.53}$ & $0.693$ \\
    \quad \textbf{proposed}: the two members & $0.9595$ & $\mathbf{1.53}$ & $\mathbf{0.769}$ \\
    \addlinespace[1pt]
    \multicolumn{4}{@{}l@{}}{\emph{Ex2, Seoul}} \\
    \quad conformal ellipsoid \cite{vogel2025conformal} & $0.9486^{\dagger}$ & $2.06$ & $\mathbf{0.942}$ \\
    \quad the same, $\Sigma_k$ propagated & $0.9501$ & $1.92$ & $\mathbf{0.942}$ \\
    \quad \textbf{proposed}: the two members & $0.9573$ & $\mathbf{1.80}$ & $\mathbf{0.942}$ \\
    \addlinespace[1pt]
    \multicolumn{4}{@{}l@{}}{\emph{Ex2, Jeju}} \\
    \quad conformal ellipsoid \cite{vogel2025conformal} & $0.9444^{\dagger}$ & $2.05$ & $\mathbf{0.942}$ \\
    \quad the same, $\Sigma_k$ propagated & $0.9467^{\dagger}$ & $1.89$ & $\mathbf{0.942}$ \\
    \quad \textbf{proposed}: the two members & $0.9509$ & $\mathbf{1.77}$ & $\mathbf{0.942}$ \\
    \addlinespace[1pt]
    \multicolumn{4}{@{}l@{}}{\emph{Ex3, $\mu_{\rm lo}=0.3$}} \\
    \quad conformal ellipsoid \cite{vogel2025conformal} & $0.9494^{\dagger}$ & $1.98$ & $0.939$ \\
    \quad the same, $\Sigma_k$ propagated & $0.9490^{\dagger}$ & $1.91$ & $\mathbf{0.940}$ \\
    \quad \textbf{proposed}: the two members & $0.9567$ & $\mathbf{1.84}$ & $\mathbf{0.940}$ \\
    \addlinespace[1pt]
    \multicolumn{4}{@{}l@{}}{\emph{Ex3, $\mu_{\rm lo}=0.2$}} \\
    \quad conformal ellipsoid \cite{vogel2025conformal} & $0.9488^{\dagger}$ & $1.92$ & $0.000$ \\
    \quad the same, $\Sigma_k$ propagated & $0.9499^{\dagger}$ & $1.86$ & $\mathbf{0.891}$ \\
    \quad \textbf{proposed}: the two members & $0.9571$ & $\mathbf{1.79}$ & $0.872$ \\
    \bottomrule
  \end{tabular}}
\end{table}

\subsection{Breadth: the other five records}\label{ssec:realwind}
Example~2 uses one record. The level of Proposition~\ref{prop:cal} is claimed for \emph{any} law,
so what remains to be checked is whether it survives records that differ from one another in kind
and not merely in scale. Everything else is held fixed: the same plant and $\Ak$, the same scheme
of Section~\ref{sec:tube}, the same $\tau$, merge budget and path-wise level rule, and the mapping
from \eqref{eq:vrel} through Appendix~\ref{app:aero}. A sedan's real-wind lateral error is only
$1$--$2$\,cm, so the $0.15$\,m lane box never binds; what the cells measure is therefore the box
each method claims, read directly against held-out error on the two constrained pose directions.
The mixture is fitted to the station's $a_{y,k}$ record at four components: BIC returns the cap of
the search at every city, and by
Proposition~\ref{prop:cal} the level does not depend on it. That level and the reported coverage
use two disjoint sets of error trajectories. The tube is calibrated path-wise at $\alpha/2$ and each
comparator at $\alpha$, so the tube carries the stricter budget and the comparison is conservative
in its disfavor.

One property of the record decides what these cells certify. Hourly wind is strongly
autocorrelated, and the sequences here are drawn by resampling the record i.i.d.\ rather than
reading it in its measured order. By the division of Section~\ref{ssec:sys} that choice is not what
makes the level valid; what it buys is the propagation, and the cost of doing without it
is large, the ordered record spreading the settled lateral error by roughly a factor of two. The
cells are therefore a statement about the i.i.d.\ marginal of the observed pool rather than a fresh
draw from the atmosphere, and deployment on the ordered process is re-calibration on ordered
blocks, not a different guarantee.

The measured cross-road gust already shows the two kinds of difference
(Fig.~\ref{fig:disturb}, on a common absolute axis): its standard deviation ranges over
$4.7$--$6.9$\,m/s across the six stations,
Seoul's record is bimodal, and Busan skews positive where the others skew negative. The quadratic
side force sharpens both, carrying the gust acceleration to a skew from $-0.60$ at Gangneung to
$+0.53$ at Busan and an excess kurtosis of $+4.60$. Pushed through the error recursion that
heterogeneity survives, though
damped: the settled lateral error is skewed with the same station-dependent \emph{sign},
$-0.56$ at Gangneung against $+0.39$ at Busan, with excess kurtosis up to $+1.20$. No single
unimodal family of fixed shape fits all six, which is the situation
Section~\ref{ssec:cover} addresses: the mixture supplies the shape, the order
statistic supplies the level, and coverage does not depend on the former being right.

\Figure[!t](topskip=0pt, botskip=0pt, midskip=0pt)[width=0.86\columnwidth]{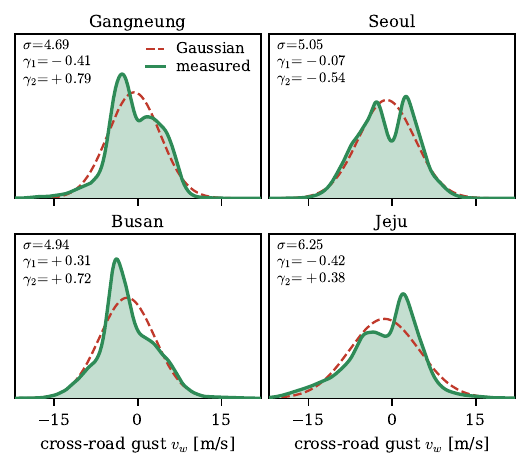}
{Measured cross-road gust $v_w$ at four of the six stations, on a \emph{common absolute} axis
 (solid), against a Gaussian of the same mean and standard deviation (dashed); $\sigma$ in m/s,
 skewness $\gamma_1$, excess kurtosis $\gamma_2$.\label{fig:disturb}}

Each method claims a box, and the quantity measured is the out-of-sample coverage of that box,
over the $18$ city--step cells $k\in\{1,6,11\}$ against a demanded $1-\eta=0.95$. The
moment-matched Gaussian quantile, the rule a two-moment summary of the propagated law
invites, covers $0.825$ of the real error in
the mean and $0.809$ at its worst cell, and it misses in \emph{all $18$}, because it fits a
symmetric two-moment summary to a law whose skew changes sign between stations. So does a
per-facet reference: the out-of-sample marginal quantile, read one facet at a time, covers $0.826$
and misses in all $18$ as well, so part of what the Gaussian rule is being charged with here is
the per-facet convention rather than its Gaussianity. Every scheme that calibrates the box jointly
holds in every cell: the propagated tube covers $0.9992$ in the mean and never drops below
$0.9965$, the conformal ellipsoid $0.9996$ and $0.9983$, both clear of the demanded level. The
fitted mixture is wrong in six different ways and the level of Proposition~\ref{prop:cal} survives
all six, which is what it is introduced for and what a moment-matched rule cannot claim.

These cells separate the two set-based constructions on tightness, and only modestly. On the settled
error, averaged over the six stations, the propagated tube requires $3.96$\,cm on the $e_y$ facet
where a conformal ellipsoid requires $4.53$: an advantage of
$13\%$, close to the $9.5\%$ the same facet comparison returns on the split-$\mu$ surface. On
neither plant is that advantage the shape's: the union member is the looser of the two on both, so
what the tube gains on a fixed box belongs to the propagation and the level rule, which is the
reading Section~\ref{ssec:excess} already separated.

%% file: sections/07-conclusion.tex
\section{Conclusion}\label{sec:conclusion}

Over nine settings, propagating the covariance rather than estimating it reduces the excess of the
predicted reach in every one of them, by up to $7.8\%$, whatever the gain, the wind record or the
road surface; the full construction reduces it in eight of the nine, by up to $14\%$, and concedes
half of one per cent on the planar plant. The union is not the
sharper of the two sets; it serves as a second member, admitting initial states the single
ellipsoid refuses. That adds $8.8$ to $13.4\%$ to what the ellipsoid member certifies alone on the
planar plant, where the input reserve binds, less on the split-$\mu$ surface and nothing on the
measured records, where the pose box is wide relative to the error. Against the published
construction the family leads by $6.7$ to $13.1\%$ on the planar plant, and at the harsher
contrast certifies a region where it admits none.

What the guarantee rests on divides in two. Coverage needs only trajectories drawn i.i.d.\ of one
another and is indifferent to dependence within a trajectory, whereas independence across steps is
what the propagation needs: a disturbance with memory leaves the barrier the wrong shape and costs
tightness rather than coverage. Finite memory can be carried in the state, as the held gust does,
which restores the propagation but not stationarity of the settled law. All of it is claimed over
the transient, and on runs whose input is applied unclipped.

\noindent\emph{Data availability.} The wind records are public hourly observations from the
Open-Meteo API \cite{openmeteo}, which redistributes the ERA5 reanalysis \cite{era5}. The
comparator rows are computed by our own implementation of
\cite{vogel2025conformal}, agreeing with the set construction released at the repository and
commit that reference gives to $2\times10^{-15}$ on the conformal quantile and on both
tightenings, over every step and facet, and following its split of the
calibration sample into a half that carries the covariance and a half that carries the level. The
released score subtracts no mean and the comparator here does not either; the split is even here
where the released driver takes it at one to two, so the comparator carries the same calibration
budget as everything else in the tables.

%% file: sections/08-appendix.tex
\appendices

\section{Disturbance models for Examples~2 and~3}\label{app:dist}
Examples~2 and~3 share the plant, constraints and gain of Section~\ref{ssec:setup4} and differ only
in the law driving \eqref{eq:sys}, fitted to the records in Section~\ref{ssec:wind}. Collected here
is the path from a wind record to a state disturbance, and Example~3's surface event, synthesized
rather than measured.

\subsection{The channel and its hold}\label{app:chan}
The gust enters \eqref{eq:sys} through two channels,
\begin{equation*}
  w_k=b\,a_{y,k}+\operatorname{diag}(\sigma_{\rm ch})\varepsilon_k,\qquad
  b=\Big[\tfrac{T_s^{2}}{2},\ T_s,\ 0,\ c_\psi\Big]^{\!\top},
\end{equation*}
with $a_{y,k}$ [m/s$^2$] the gust's lateral acceleration, $\varepsilon_k\sim\N(0,I_4)$ a channel noise
with $\sigma_{\rm ch}=(0.001,\allowbreak 0.010,\allowbreak 0.001,\allowbreak 0.003)$, and $b$ the
increment a lateral acceleration held over one sample produces, with $c_\psi=0.02$.

For the reason Section~\ref{ssec:wind} gives, the gust is drawn once per $N_h=10$-sample ($1$\,s)
cycle and held. With $p_k=(k{-}1)\bmod N_h$ the
augmented state $\zeta_k=[e_k^\top,a_{y,k}]^\top\in\R^5$ obeys
\begin{equation}\label{eq:zoh}
  \begin{gathered}
    \zeta_{k}=\bar A_k\,\zeta_{k-1}+\bar w_k,\\
    \bar A_k=\begin{bmatrix}\Ak & b\\[2pt] 0 & \varpi_k\end{bmatrix},\quad
    \bar w_k=\begin{bmatrix}\operatorname{diag}(\sigma_{\rm ch})\varepsilon_k\\[2pt] \varepsilon_{g,k}\end{bmatrix},
  \end{gathered}
\end{equation}
with $\varpi_k=0$ at a refresh ($p_k=0$) and $1$ while the gust is carried, and
$\varepsilon_{g,k}\sim\hat P_g$ at a refresh and $0$ in between, $\hat P_g$ being the gust law
\eqref{eq:aymix} fitted in Section~\ref{ssec:wind}. Holding rather than filtering preserves the
shape of $\hat P_g$, which a
first-order filter would convolve toward a Gaussian. Carrying the memory in the state is the
standard treatment of a colored disturbance \cite{bryson1975,milhdbk1797} and keeps the innovation
independent across steps, as Lemma~\ref{lem:prop} requires; the lemma covers the step-dependent
$\bar A_k$ verbatim, so the tube is built in $\R^5$ and read on the pose coordinates. The held state
carries the fitted law at every step, reproducing the record's own $a_y$ deviation, and the
stationary pose deviations are $(0.010,\allowbreak 0.012,\allowbreak 0.002,\allowbreak 0.008)$.

\subsection{From wind speed to lateral acceleration}\label{app:aero}
Let $(u_{w,k},v_{w,k})$ be the tailwind and cross-road components of the measured gust, resolved on
a road whose heading is not recorded and is therefore taken at its most exposed orientation,
perpendicular to the station's speed-weighted prevailing wind. The load is set by the wind relative
to the vehicle,
\begin{equation}\label{eq:vrel}
  V_{\rm rel}=\sqrt{(V_x-u_{w})^2+v_{w}^2},
\end{equation}
at the aerodynamic yaw angle $\psi_w=\operatorname{atan2}(v_{w},V_x-u_{w})$, and acts as a side
force
\begin{equation*}
  F_w=\tfrac12\rho_a A_f V_{\rm rel}^2\,C_S(\psi_w)
\end{equation*}
referenced to the frontal area $A_f$. The side-force coefficient rises with yaw angle and turns
over as the flow separates from the leeward flank \cite{hucho1998aero,howell2016side}, so we take
the standard piecewise form with saturation angle $\psi^\star=30^\circ$,
\begin{equation*}
  \begin{aligned}
    C_S(\psi_w)&=\operatorname{sat}_{\psi^\star}\!\big(c_S\psi_w\big),\\
    \operatorname{sat}_{\psi^\star}(x)&=\operatorname{sign}(x)\min\{|x|,c_S\psi^\star\}.
  \end{aligned}
\end{equation*}
The saturation is not cosmetic: the record reaches $|\psi_w|$ of $40$--$85^\circ$ at these
speeds. The gust magnitude and the
center of pressure are
\begin{equation*}
  a_{y,k}=\frac{F_{w,k}}{m_v},\qquad l_{\rm cp}=l_{\rm wb}\frac{c_M}{c_S},
\end{equation*}
the side force acting at $l_{\rm cp}$ ahead of the center of gravity
\cite{brandt2022crosswind}; only the ratio $c_M/c_S$ enters. With $\rho_a=1.2$\,kg/m$^3$,
$A_f=2.2$\,m$^2$, $c_S=2.4$ and $c_M=0.33$ per radian and $l_{\rm wb}=2.68$\,m this gives
$l_{\rm cp}=0.37$\,m and a peak $C_S$ of $1.26$, inside the passenger-car range.

The yaw acceleration is $\ddot\psi_w=(m_vl_{\rm cp}/I_z)a_y$, and each of $a_y$ and $\ddot\psi_w$
moves a position and a rate over one sample, so the exact channel vector is
\begin{equation*}
  \begin{aligned}
    b&=\Big[\tfrac{T_s^2}{2},\ T_s,\
            \tfrac{m_vl_{\rm cp}}{I_z}\tfrac{T_s^2}{2},\ \tfrac{m_vl_{\rm cp}}{I_z}T_s\Big]^{\!\top}\\
     &=[0.0050,\ 0.100,\ 0.0010,\ 0.0202]^{\top},
  \end{aligned}
\end{equation*}
which is the $b$ of Appendix~\ref{app:chan} with $c_\psi$ rounded to $0.02$ and the third entry
dropped: that entry is a yaw \emph{angle} increment a factor of twenty below the rate increment
beside it. The dropped entry is not free, and restoring it would move the settled yaw deviation by
about a tenth; the four-entry $b$ is the model every table reports.

\subsection{The split-$\mu$ surface}\label{app:mu}
The force difference across the track carries a yaw moment,
\begin{equation*}
  \ddot\psi_\mu=\frac{\Delta F_x\,t_w}{2I_z},\qquad
  \Delta F_x=\lambda_b(\mu_{\rm hi}-\mu_{\rm lo})\,\frac{m_vg_0}{2},
\end{equation*}
with track $t_w=1.55$\,m, gravity $g_0=9.81$\,m/s$^2$ and a utilization $\lambda_b$, carried because
$\Delta F_x$ at $\lambda_b=1$ is the whole difference the surfaces \emph{can} transmit. The imbalance is in traction, not braking, so the run carries no longitudinal
acceleration and $V_x$, with it $\Ak$, stays where Example~2 fixed it.

The event is held on the same cycle as the gust and carried in its own state, so
$\zeta_k=[e_k^\top,a_{y,k},\ddot\psi_{\mu,k}]^\top\in\R^6$ and \eqref{eq:zoh} gains a column,
\begin{equation*}
  \bar A_k=\begin{bmatrix}\Ak & b & b_\mu\\[2pt] 0 & \varpi_k & 0\\[2pt] 0 & 0 & \varpi_k\end{bmatrix},
  \qquad b_\mu=\Big[0,\ 0,\ \tfrac{T_s^{2}}{2},\ T_s\Big]^{\!\top},
\end{equation*}
with a patch on a fraction $p_\mu=0.10$ of the held intervals carrying $\ddot\psi_\mu$ at a $5\%$
spread, so at a refresh the two innovations are drawn jointly and the propagated mixture is the
\emph{product} of the fitted wind law \eqref{eq:aymix} with that two-state factor.